\documentclass[11pt,a4paper]{article}
\usepackage[T1]{fontenc}
\usepackage[utf8]{inputenc}
\usepackage{lmodern}
\usepackage{amsmath,amssymb,amsthm,mathtools,esint}
\usepackage[a4paper,margin=23.5mm]{geometry}
\usepackage{enumitem,booktabs,microtype,needspace}
\usepackage[hidelinks,unicode,hyperfootnotes=false]{hyperref}
\hypersetup{bookmarksnumbered=true,pdftitle={Sharp Quantitative Stability for Planar Mean Distortion Energies},pdfauthor={Ti Ren Huang, Bian Yao Kai}}
\allowdisplaybreaks[1]
\setlist[enumerate]{label=\textup{(\roman*)},leftmargin=2.6em,itemsep=0.2em,topsep=0.3em}
\theoremstyle{plain}
\newtheorem{theorem}{Theorem}[section]
\newtheorem{lemma}[theorem]{Lemma}
\newtheorem{proposition}[theorem]{Proposition}
\newtheorem{corollary}[theorem]{Corollary}
\theoremstyle{definition}
\newtheorem{remark}[theorem]{Remark}
\newtheorem{example}[theorem]{Example}
\numberwithin{equation}{section}
\DeclareMathOperator{\cof}{cof}
\DeclareMathOperator{\tr}{tr}
\newcommand{\R}{\mathbb R}
\newcommand{\Z}{\mathbb Z}
\newcommand{\op}{\mathrm{op}}
\newcommand{\HS}{\mathrm{HS}}
\newcommand{\per}{\mathrm{per}}
\makeatletter
\renewcommand{\@maketitle}{%
  \newpage\null\vskip 2em%
  \begin{center}%
    {\Large\bfseries \@title\par}%
    \vskip 1.5em%
    {\normalsize\lineskip .5em%
      \begin{tabular}[t]{c}\@author\end{tabular}\par}%
    \vskip 1em%
    {\large\@date}%
  \end{center}%
  \par\vskip 1.5em}
\makeatother
\title{Sharp Quantitative Stability for Planar Mean Distortion Energies}
\author{Ti Ren Huang$^{1}$, Bian Yao Kai$^2$\\[0.6em]
\small $^1$School of Science, Zhejiang Sci-Tech University, Hangzhou 310018, China\\
\small $^2$School of Mathematical Sciences, East China Normal University, Shanghai 200241, China\\
\small Corresponding author: Ti Ren Huang.\\[0.3em]
\footnotesize E-mail: \href{mailto:htiren@zstu.edu.cn}{htiren@zstu.edu.cn};
\href{mailto:bianyaokai0322@163.com}{bianyaokai0322@163.com}.}
\date{}
\begin{document}
\maketitle

\begin{abstract}
We establish quantitative stability estimates for nonconformal affine minimizers of planar mean distortion energies. Suppose the convex density is quadratically nondegenerate near the extremal distortion. For prescribed affine boundary values, the energy deficit $\Delta$ controls the displacement at rate $\sqrt{\Delta}$ in every finite $L^p$ norm and $\sqrt{\Delta\log(\mathrm e/\Delta)}$ in the uniform norm. Periodic maps satisfy the same estimates modulo translations. With one vertex fixed, the logarithmic correction also enters the finite $L^p$ and boundary $L^1$ estimates. If the density is also $C^2$ there, these rates are sharp even for maps and inverses converging in any prescribed $C^k$ norm. The estimates extend to nonconformal spiral stretches in fixed relative homotopy classes on annuli.
We answer Questions~1--4 of Balogh, B\"or\"oczky, and Mester.
\end{abstract}


\section{Introduction and main results}

We study the quantitative stability of nonconformal affine minimizers
of planar mean distortion energies and of spiral stretches on annuli.
Suppose that the energy $E$ has a unique minimizer $f_*$ in a given
admissible class. For $1\le p\le\infty$, we seek estimates of the form
\[
\|f-f_*\|_{L^p}\le \omega_p(\Delta),\qquad
\Delta=E(f)-E(f_*),\qquad
\omega_p(\delta)\longrightarrow0
\quad(\delta\downarrow0).
\]
Our aim is to determine the sharp order of $\omega_p$ and its
dependence on $p$ and the boundary normalization.

Affine stretches on rectangles and spiral stretches on annuli arise as minimizers in classical planar distortion problems \cite{AIMO,IMO,IO}. For rectangles with paired opposite sides, Feng, Hu, and Shen \cite{FHS} proved the extremality of the affine stretch and its uniqueness under strict convexity and a point normalization. On annuli, Balogh, F\"assler, and Platis \cite{BFP} proved the extremality of spiral stretches for the weight $|z|^{-2}$. For prescribed boundary values, Feng, Hu, and Shen \cite{FHS} subsequently removed the assumption of local $W^{1,2}$ regularity.

The stability of extremal mappings concerns the relation between
energy convergence and convergence of mappings.
Martin and Yao studied the existence and regularity of critical
points for $L^p$-distortion functionals \cite{MYexist} and the
uniqueness of extremals under additional hypotheses \cite{MYunique}.
They also established Radon--Riesz criteria for strong Sobolev
convergence \cite{MYRR}.

For affine and spiral stretches, Balogh, Böröczky, and Mester \cite{BBM} established quantitative convergence rates in terms of the energy deficit. In the rectangular setting with full affine boundary values and a globally uniformly convex density, they obtained the square-root rate for \(1\le p<2\) and a rate of order \(\Delta^{1/(2p)}\) for general finite \(p\). The sharp rate for \(p\ge2\) and the corresponding estimate in the uniform norm remained open.

We answer the four questions posed by Balogh, B\"or\"oczky, and
Mester \cite{BBM} in the nonconformal setting.
Under full affine boundary values, we establish the square-root
rate for every finite $p$ and a logarithmically corrected rate
for $p=\infty$.
We also obtain stability estimates under periodic boundary conditions
and for spiral stretches on annuli.
These rates are sharp under appropriate local assumptions on
the density.

We use the distortion defined by the Euclidean operator norm:
\[
K_f(x)=
\begin{cases}
\displaystyle\frac{\|Df(x)\|_{\op}^2}{J_f(x)},&J_f(x)>0,\\[6pt]
1,&J_f(x)=0,
\end{cases}
\qquad J_f=\det Df.
\]
For an orientation-preserving mapping of finite
distortion, $J_f\ge0$ and
$Df=0$ almost everywhere on $\{J_f=0\}$.
Let $\varphi:[1,\infty)\to[1,\infty)$ be finite-valued, continuous, nondecreasing and convex, with $\varphi(1)=1$.
On a bounded planar domain $\Omega$, we consider the energy
\[
E_\varphi(f)=\int_\Omega\varphi(K_f)\,dx.
\]
For a matrix $M\in GL^+(2)=\{M\in\R^{2\times2}:\det M>0\}$, its distortion is
\[
K(M)=\frac{\|M\|_{\op}^2}{\det M}.
\]
For full affine boundary data, let $\Omega\subset\R^2$ be a bounded Lipschitz domain, let $A\in GL^+(2)$ be nonconformal, and write
\[
P=A\Omega,\qquad B=A^{-1},\qquad \ell_M(x)=Mx,\qquad
s=K(A)=\frac{\|A\|_{\op}^2}{\det A}>1.
\]
The admissible class $\mathcal A_A(\Omega)$ consists of homeomorphisms $f:\overline\Omega\to\overline P$ that preserve orientation in $\Omega$, belong to $W^{1,1}(\Omega;\R^2)$, have finite distortion and finite energy, and satisfy $f=\ell_A$ on $\partial\Omega$.
The energy deficit relative to the affine map is
\[
\Delta_\varphi(f)=E_\varphi(f)-E_\varphi(\ell_A)
=E_\varphi(f)-|\Omega|\varphi(s).
\]
For fixed $\Omega,A,\varphi$, this deficit is equivalent to
the relative deficit used in \cite{BBM}.
We write $\Delta=\Delta_\varphi(f)$ when the setting is clear.
Constants may depend on the domain, $A$, and the stated parameters of $\varphi$, but not on $f$ or $\Delta$.

At the extremal distortion $s$, fix a positive supporting slope $a$, that is,
\begin{equation}\label{eq:support}
a>0,\qquad
\varphi(t)\ge\varphi(s)+a(t-s)\quad(t\ge1).
\end{equation}
Thus $a$ belongs to the subdifferential $\partial\varphi(s)$. Denote the difference between $\varphi$ and its supporting line by
\[
R_\varphi(t)=\varphi(t)-\varphi(s)-a(t-s).
\]
Under full affine boundary values, \eqref{eq:support} alone gives $L^2$ stability. For the inverse $W^{1,2}$ estimate and the full range of displacement bounds, we assume
\begin{equation}\label{eq:quadratic}
R_\varphi(t)\ge \kappa\,\frac{(t-s)^2}{t}, \quad(t\ge1)
\end{equation}
for some $\kappa>0$.
By convexity, it suffices to impose a quadratic lower bound near $s$; see Lemma~\ref{lem:local-quadratic}. In particular, the condition holds if $\varphi$ is $C^2$ near $s$ and $\varphi''(s)>0$. It therefore includes $\varphi(t)=t^r$ for $1<r<2$, for which global uniform convexity fails.

\Needspace{8\baselineskip}
\begin{theorem}\label{thm:full}\label{thm:lowp}
Let $f\in\mathcal A_A(\Omega)$ and assume \eqref{eq:support}. Then $\Delta_\varphi(f)\ge0$, with equality if and only if $f=\ell_A$.
\par\smallskip\noindent\textup{(i)} Under the same hypothesis,
\[
 \|f-\ell_A\|_{L^2(\Omega)}^2
 \le C_{\Omega,A}\left(\int_\Omega K_f\,dx-s|\Omega|\right)
 \le \frac{C_{\Omega,A}}a\,\Delta_\varphi(f).
\]
In particular, the square-root rate holds for $1\le p\le2$.
\par\smallskip\noindent\textup{(ii)} Assume in addition \eqref{eq:quadratic}.
There exist $C>0$ and $\Delta_0\in(0,1)$, depending only on $\Omega,A,a,\kappa$, such that for $0<\Delta\le\Delta_0$,
\begin{equation}\label{eq:main-inverse}
\|f^{-1}-\ell_B\|_{W^{1,2}(P)}
\le C\sqrt\Delta,
\end{equation}
and, for every $2\le p<\infty$,
\begin{equation}\label{eq:main-lp}
\|f-\ell_A\|_{L^p(\Omega)}
\le C\sqrt p\,\sqrt\Delta.
\end{equation}
The uniform norms satisfy
\begin{equation}\label{eq:main-endpoint}
\|f-\ell_A\|_{L^\infty(\Omega)}
+\|f^{-1}-\ell_B\|_{L^\infty(P)}
\le C\sqrt{\Delta\log\frac{\mathrm e}{\Delta}}.
\end{equation}
\end{theorem}

If $\varphi$ is also $C^2$ near $s$, the rates in Theorem~\ref{thm:full}\textup{(ii)} remain sharp in arbitrarily small $C^k$ neighborhoods of the affine map and its inverse, for each prescribed integer $k\ge1$. We write $X\asymp Y$ for two-sided bounds up to constants independent of the varying parameters, and $\asymp_p$ when the constants may depend on $p$.

\begin{theorem}\label{hr-thm-sharpness}
Assume \eqref{eq:support} and \eqref{eq:quadratic}, and let $\varphi$ be $C^2$ near $s$. Fix $\Omega,A,\varphi$ and an integer $k\ge1$. There exist two families $f_t,f_\rho\in\mathcal A_A(\Omega)$ with positive deficits tending to zero, both satisfying
\begin{equation}\label{hr-eq-cm-convergence}
 \|f-\ell_A\|_{C^k(\overline\Omega)}
 +\|f^{-1}-\ell_B\|_{C^k(\overline P)}
 \longrightarrow0.
\end{equation}
\begin{enumerate}
\item For every fixed $1\le p<\infty$, as $t\downarrow0$,
\begin{equation}\label{hr-eq-fixed-p}
\begin{aligned}
 \|f_t-\ell_A\|_{L^p(\Omega)}
 &\asymp_p\sqrt{\Delta_\varphi(f_t)},\\
 \|f_t^{-1}-\ell_B\|_{W^{1,2}(P)}
 &\asymp\sqrt{\Delta_\varphi(f_t)}.
\end{aligned}
\end{equation}
\item Writing $\Delta_\rho=\Delta_\varphi(f_\rho)$ for the second family, we have as $\rho\downarrow0$
\begin{equation}\label{hr-eq-endpoint}
 \|f_\rho-\ell_A\|_{L^\infty(\Omega)}
 \asymp
 \|f_\rho^{-1}-\ell_B\|_{L^\infty(P)}
 \asymp
 \sqrt{\Delta_\rho\log\frac{\mathrm e}{\Delta_\rho}}.
\end{equation}
\item There exists $c>0$ such that for every sufficiently large $p$ and every $\varepsilon,\delta>0$ one can choose $f\in\mathcal A_A(\Omega)$ with
\begin{align}
 &0<\Delta_\varphi(f)<\delta,\qquad
 \|f-\ell_A\|_{C^k(\overline\Omega)}
 +\|f^{-1}-\ell_B\|_{C^k(\overline P)}
 <\varepsilon,\label{hr-eq-p-neighborhood}\\
 &\|f-\ell_A\|_{L^p(\Omega)}
 \ge c\sqrt p\,\sqrt{\Delta_\varphi(f)}.\label{hr-eq-p-growth}
\end{align}
\end{enumerate}
All mappings can be chosen as restrictions of orientation-preserving $C^\infty$ diffeomorphisms of $\R^2$ that agree with $\ell_A$ near $\partial\Omega$. Their bi-Lipschitz constants are bounded uniformly over the families and choices above.
\end{theorem}

We next turn to periodic boundary conditions. Adding a constant to $f$ preserves the energy, so we compare $f$ with a translate of $\ell_A$.
Fix $\ell>0$ and let
\[
Q=(0,\ell)\times(0,1),\qquad
\Lambda_0=\ell\mathbb Z\times\mathbb Z,\qquad
P=AQ,\qquad \Lambda=A\Lambda_0.
\]
In the periodic setting, define $\Delta_\varphi(f)$ with $Q$ in place of $\Omega$.
Consider an orientation-preserving homeomorphism of finite distortion on the whole plane,
$f\in W^{1,1}_{\mathrm{loc}}(\R^2;\R^2)$, satisfying
\begin{equation}\label{eq:equivariance}
f(x+\lambda)=f(x)+A\lambda
\quad(x\in\R^2,\ \lambda\in\Lambda_0),
\qquad
\int_Q\varphi(K_f)\,dx<\infty.
\end{equation}
Write $h=f^{-1}$ and set $b=-A\fint_P(h-\ell_B)$. Then $h-\ell_B+Bb$ has mean zero on $P$.

\begin{theorem}\label{thm:periodic}
Assume \eqref{eq:support}, \eqref{eq:quadratic}, and \eqref{eq:equivariance}. Then $\Delta_\varphi(f)\ge0$, with equality precisely when $f=\ell_A+b$.
There exist $C>0$ and $\Delta_0\in(0,1)$, depending only on $\ell,A,a,\kappa$, such that for $0<\Delta\le\Delta_0$,
\begin{align}
&\|h-\ell_B+Bb\|_{W^{1,2}(P)}\le C\sqrt\Delta, \label{eq:periodic-inverse}\\
&\|f-\ell_A-b\|_{L^p(Q)}
\le C\sqrt p\,\sqrt\Delta
\qquad(2\le p<\infty), \label{eq:periodic-lp}\\
&\|f-\ell_A-b\|_{L^\infty(Q)}+\|h-\ell_B+Bb\|_{L^\infty(P)}
\le C\sqrt{\Delta\log\frac{\mathrm e}{\Delta}}. \nonumber
\end{align}
If $f(0)=0$, then, with $d\sigma$ denoting arclength,
\begin{equation}\label{eq:pinned}
\|f-\ell_A\|_{L^\infty(Q)}
+\int_{\partial Q}|f(x)-Ax|\,d\sigma(x)
\le C\sqrt{\Delta\log\frac{\mathrm e}{\Delta}}.
\end{equation}
For each fixed $1\le p<\infty$, the same logarithmic rate holds in $L^p(Q)$. If $\varphi$ is $C^2$ near $s$, the point-normalized estimates in $L^\infty(Q)$, $L^1(\partial Q)$ and $L^p(Q)$ all have optimal order as $\Delta\downarrow0$, even for maps and inverses converging to the corresponding affine maps in any prescribed finite-order $C^k$ norm.
\end{theorem}

Indeed, $f(0)=0$ gives $|b|\le\|f-\ell_A-b\|_\infty$. It is the cost of estimating this translation that introduces the logarithm in the uncentered finite-$L^p$ bound. Lemma~\ref{lem:extension} gives the periodic extension for the paired rectangular boundary data of \cite{BBM}.

On an annulus, a prescribed rotation of the boundary circles allows different relative winding numbers. We therefore choose the comparison stretch in the relative homotopy class of the given map. Fix $0<q<1$, $k>0$ and $\theta\in[-\pi,\pi]$. Write $\mathbb A_q=\{q<|z|<1\}$, $L=\log(1/q)$ and $d\mu=|z|^{-2}d\mathcal L^2$. Consider an orientation-preserving homeomorphism $g:\overline{\mathbb A_q}\to\overline{\mathbb A_{q^k}}$ of finite distortion in $W^{1,1}(\mathbb A_q)$ with
\begin{equation}\label{eq:ann-boundary}
 g(e^{it})=e^{it},\qquad g(qe^{it})=q^ke^{i(t+\theta)} .
\end{equation}
Let $N\in\mathbb Z$ be the relative winding number, so that the continuous change in argument along the image of the positive radius from $1$ to $q$ is $\theta+2\pi N$. The comparison stretch and deficit in this class are
\[
\begin{aligned}
 S_N(z)&=z|z|^{k-1}\exp\!\left(-i\frac{\theta+2\pi N}{L}\log|z|\right),\\
 \Delta_N(g)&=\int_{\mathbb A_q}\varphi(K_g)\,d\mu-2\pi L\varphi(s_N),
\end{aligned}
\]
where $s_N$ is the constant distortion of $S_N$.

\begin{theorem}\label{thm:annulus}
Let $g$ have finite energy and belong to the relative homotopy class of $S_N$. Assume $s_N>1$ and \eqref{eq:support} and \eqref{eq:quadratic} at $s=s_N$. Then $\Delta_N(g)\ge0$, with equality precisely when $g=S_N$. There are constants $C>0$ and $\Delta_0\in(0,1)$ depending only on $q,k,\theta,N,a,\kappa$ such that, for $0<\Delta=\Delta_N(g)\le\Delta_0$,
\[
\begin{aligned}
 \|g^{-1}-S_N^{-1}\|_{W^{1,2}(\mathbb A_{q^k})}
 &\le C\sqrt\Delta,\\
 \|g-S_N\|_{L^p(\mathbb A_q,d\mu)}
 &\le C\sqrt{p\Delta} \qquad(2\le p<\infty),\\
 \|g-S_N\|_{L^\infty(\mathbb A_q)}+\|g^{-1}-S_N^{-1}\|_{L^\infty(\mathbb A_{q^k})}
 &\le C\sqrt{\Delta\log(\mathrm e/\Delta)} .
\end{aligned}
\]
If $\varphi$ is also $C^2$ near $s_N$, the rates are sharp. For each prescribed integer $j\ge1$, the matching maps and their inverses can be chosen to converge in $C^j$ on the closed annuli to $S_N$ and $S_N^{-1}$, respectively.
\end{theorem}

The above results answer Questions~1--4 of Balogh, B\"or\"oczky,
and Mester \cite{BBM} in the nonconformal setting.
For Question~1, we establish the sharp square-root rate in every
finite $L^p$ norm.
For Question~2, we show that the optimal displacement
rates remain unchanged even under uniform $C^k$ bounds
on the mappings and their inverses, for any prescribed integer $k\ge1$.
For Question~3, we establish the sharp uniform modulus
$\sqrt{\Delta\log(\mathrm e/\Delta)}$.
For Question~4, we obtain the same sharp modulus for the boundary
$L^1$ error under paired boundary values with one fixed vertex.
The sharpness results assume that $\varphi$ is $C^2$ near the
extremal distortion.

We further establish exponential integrability estimates with
the optimal exponent and sharp bounds for the forward gradient
under additional Sobolev regularity. For full affine boundary
values, we also establish stability under strict convexity
without quadratic nondegeneracy.

The paper is organized as follows.
Section~\ref{sec:inverse} develops the inverse energy formulation
and norm transfer estimates.
Section~\ref{sec:stability} establishes the affine and periodic
stability estimates.
Section~\ref{sec:optimality} establishes the sharpness of these estimates.
Sections~\ref{sec:gradient} and~\ref{sec:convexity} study forward
gradient estimates and degenerate convex densities, respectively.
Section~\ref{sec:annuli} extends the results to spiral stretches
on annuli.

\section*{Methodology}
\addcontentsline{toc}{section}{Methodology}
We prove Theorems~\ref{thm:full} and~\ref{thm:periodic} by passing to
the inverse map. For Theorem~\ref{thm:full}\textup{(i)}, integration
by parts eliminates the one derivative left uncontrolled
by~\eqref{eq:lowp-directional}. Under the quadratic lower bound~\eqref{eq:quadratic}, the deficit
controls the Dirichlet energy of the inverse displacement. A weighted
Jacobian identity transfers the finite $L^p$ estimates to the forward
map. Openness of the inverse map and estimates on concentric circles
give the uniform bound. For Theorem~\ref{hr-thm-sharpness}, we perturb
the affine inverse by a fixed smooth profile for the finite $L^p$ norms
and by a regularized logarithm for the uniform norm. Subtracting the
value of the periodic logarithmic profile at one vertex preserves
the energy and gives the matching boundary lower bound in
Theorem~\ref{thm:periodic}. Logarithmic coordinates reduce
Theorem~\ref{thm:annulus} to the periodic case.

We used ChatGPT (OpenAI, GPT-5.6) to help draft and revise parts
of the introduction and Sections~\ref{sec:optimality}--\ref{sec:gradient}
and to check proofs, calculations and references. Its draft on
Question~2 included an earlier version of the logarithmic construction
in Theorem~\ref{hr-thm-sharpness} and the forward gradient estimates
in Section~\ref{sec:gradient}. Following its suggestions, we added a
reference for the Gehring--Lehto theorem in Lemma~\ref{lem:inverse},
explained why closed fundamental cells suffice in
Lemma~\ref{lem:taylor}\textup{(iii)} and stated the hypotheses on the
annular map explicitly in Proposition~\ref{prop:ann-global}.
We used OpenAI's
Codex (GPT-5.6) to draft this section from the manuscript and the review.
\newpage

\section{Inverse energy and norm transfer}\label{sec:inverse}

Throughout this paper, we use the Hilbert--Schmidt norm
$
|M|_{\HS}^2=\tr(M^{\mathsf T}M).
$

Let $D=\Omega$ for full affine boundary values and $D=Q$ for periodic data. In both cases put $P=AD$, $B=A^{-1}$, and $h=f^{-1}$. Throughout this section we normalize the inverse perturbation by
\begin{equation}\label{eq:periodic-normalization}
 u=h-\ell_B-c,\qquad b=-Ac,\qquad
 c=\begin{cases}
 0 & \text{(full affine data)},\\
 \displaystyle\fint_P(h-\ell_B) & \text{(periodic data)}.
 \end{cases}
\end{equation}
Here $\fint_P$ denotes the integral average. Thus $u$ has zero boundary trace in the first case and zero mean in the second. We first establish the inverse energy identities and then
derive coercivity estimates in terms of the energy deficit.

\subsection{Inverse energy and coercivity}

\begin{lemma}\label{lem:inverse}
Let $U,V\subset\R^2$ be bounded domains, and let $f:U\to V$ be an orientation-preserving homeomorphism of finite distortion,
with $f\in W^{1,1}_{\mathrm{loc}}(U;\R^2)$ and $K_f\in L^1(U)$.
Set $h=f^{-1}$. Then $h\in W^{1,2}(V;\R^2)$, has finite distortion, and satisfies the Lusin $N$ property.
For every nonnegative Borel function $\psi:U\to[0,\infty]$,
\begin{equation*}
\int_V\psi(h(y))J_h(y)\,dy=\int_U\psi(x)\,dx.
\end{equation*}
Moreover,
\begin{align*}
\int_V\|Dh\|_{\op}^2\,dy=\int_UK_f\,dx,\qquad
\int_V|Dh|_{\HS}^2\,dy
=\int_U\bigl(K_f+K_f^{-1}\bigr)\,dx.
\end{align*}
\end{lemma}
Here the Lusin $N$ property means that
$h$ maps sets of planar Lebesgue measure
zero to sets of planar Lebesgue measure zero.

\begin{proof}
By \cite[Theorem~2.1]{HKO}, we have
$h\in W_{\mathrm{loc}}^{1,2}(V;\R^2)$.
Moreover, $h$ has finite distortion by \cite{HK}
and satisfies the Lusin $N$ property by
\cite[Section~2.2]{HKO}.
The change-of-variables formula follows from the area formula
and the injectivity of $h$.

By the Gehring--Lehto differentiability theorem for planar
Sobolev homeomorphisms, both $f$ and $h$ are differentiable
almost everywhere \cite{HKO}.
Let $E\subset U$ be the null set where $f$ is not
differentiable. By the change-of-variables formula,

\[
\int_{h^{-1}(E)}J_h(y)\,dy=|E|=0.
\]
Thus $f$ is differentiable at $h(y)$ for almost every
$y$ with $J_h(y)>0$.
Since $h$ is also differentiable almost everywhere,
differentiating $f\circ h=\mathrm{id}$ at such points
gives
\[
Df(h(y))Dh(y)=I,
\]
and hence
\[
Dh(y)=Df(h(y))^{-1}.
\]
If $\lambda_1\ge\lambda_2>0$ are the
singular values of $Df(h(y))$, then
\[
K_f(h(y))=\frac{\lambda_1}{\lambda_2},
\qquad
J_h(y)=\frac{1}{\lambda_1\lambda_2}.
\]
Consequently,
\[
\|Dh(y)\|_{\op}^2
=K_f(h(y))J_h(y)
\]
and
\[
|Dh(y)|_{\HS}^2
=\bigl(K_f(h(y))+K_f(h(y))^{-1}\bigr)
J_h(y).
\]
On $\{J_h=0\}$, finite distortion of $h$ implies $Dh=0$ almost everywhere,
so these two identities hold almost everywhere once their right-hand sides are defined to be zero on that set.
Substituting $\psi=K_f$ and $\psi=K_f+K_f^{-1}$ into
the change-of-variables formula yields both energy formulas.
Since $K_f\ge1$,
\[
\int_V|Dh|_{\HS}^2\le2\int_UK_f<\infty.
\]
Also, $h(V)=U$ is bounded, so $h\in L^2(V)$ and hence $h\in W^{1,2}(V)$.
\end{proof}

Finite energy and \eqref{eq:support} imply $K_f\in L^1(D)$. For full affine boundary values, Lemma~\ref{lem:inverse} and $h=\ell_B$ on $\partial P$ give $u\in W_0^{1,2}(P;\R^2)\cap C(\overline P;\R^2)$. In the periodic case the lemma applies locally, and $u$ is continuous, bounded, and $\Lambda$-periodic. In either case $\int_P Du=0$, by the zero trace or by cancellation of the traces on opposite sides.

For periodic data, the following identity evaluates the inverse energy on a fixed cell.
Let
\[
Q_0=[0,\ell)\times[0,1),\qquad P_0=AQ_0.
\]
Since
\[
h(y+A\lambda)=h(y)+\lambda,
\qquad \lambda\in\Lambda_0,
\]
the sets $h(P_0)+\lambda$, $\lambda\in\Lambda_0$,
partition $\mathbb R^2$. Hence, for every
nonnegative $\Lambda_0$-periodic Borel function $q$,
\begin{equation}\label{eq:cell-replace}
\int_{h(P_0)}q(x)\,dx
=\int_{Q_0}q(x)\,dx.
\end{equation}
Indeed, translating the pieces
$h(P_0)\cap(Q_0+\lambda)$ back to $Q_0$
gives a partition of $Q_0$, and periodicity
preserves their integrals.
Applying the inverse change-of-variables
formula from Lemma~\ref{lem:inverse}
and then \eqref{eq:cell-replace} with
$q=K_f$ and $q=K_f+K_f^{-1}$, respectively,
we obtain
\begin{equation}\label{eq:periodic-energy}
\int_P\|Dh\|_{\op}^2\,dy
=\int_Q K_f\,dx,
\qquad
\int_P|Dh|_{\HS}^2\,dy
=\int_Q(K_f+K_f^{-1})\,dx.
\end{equation}
Since $P$ and $P_0$, as well as $Q$ and $Q_0$,
differ only by null sets, the Lusin $N$ property of $h$
allows us to use the open fundamental cells.

The following identity relates the Dirichlet energy of the
inverse perturbation to the deficit in mean distortion.
\begin{proposition}\label{prop:energy}
Suppose that $f$ belongs to either boundary class and $K_f\in L^1(D)$. With the notation of \eqref{eq:periodic-normalization}, we have
\begin{equation*}
\int_DK_f\,dx\ge s|D|,
\end{equation*}
and
\begin{equation}\label{eq:exact-energy}
\begin{aligned}
\int_P|Du|_{\HS}^2\,dy
={}&(1-s^{-2})
\left(\int_DK_f\,dx-s|D|\right)+s^{-2}\int_D\frac{(K_f-s)^2}{K_f}\,dx.
\end{aligned}
\end{equation}
In the periodic case \eqref{eq:exact-energy} holds for every choice of the constant $c$, since only $Du$ occurs. If $a>0$ is a supporting slope for $\varphi$ at $s$, then
\begin{equation}\label{eq:deficit-split}
\Delta_\varphi(f)
=
a\left(\int_DK_f\,dx-s|D|\right)+\int_DR_\varphi(K_f)\,dx
\ge0.
\end{equation}
\end{proposition}

\begin{proof}
In the full-boundary case, the zero trace of $u$ gives
$\int_P Du=0$. The same identity follows from
periodicity in the periodic case. Hence
$
\fint_P Dh=B.
$
Since the squared operator norm is convex,
Jensen's inequality and the inverse energy formula
(or \eqref{eq:periodic-energy} in the periodic case)
yield
\[
\begin{aligned}
\int_D K_f\,dx
&=\int_P\|Dh\|_{\op}^2\,dy\ge |P|\left\|\fint_P Dh\right\|_{\op}^2=|P|\|B\|_{\op}^2=s|D|.
\end{aligned}
\]
Here we used $|P|=\det A\,|D|$ and
$\det A\,\|A^{-1}\|_{\op}^2=K(A)=s$.

Next, since $Dh=B+Du$ and $\int_P Du=0$,
the cross term in the expansion of
$|Dh|_{\HS}^2$ vanishes upon integration.
Therefore,
\[
\begin{aligned}
\int_P|Du|_{\HS}^2\,dy
&=\int_P|Dh|_{\HS}^2\,dy
  -|P||B|_{\HS}^2=\int_D
\bigl(K_f+K_f^{-1}-s-s^{-1}\bigr)\,dx,
\end{aligned}
\]
where we used the inverse energy formula and
\[
|P||B|_{\HS}^2=(s+s^{-1})|D|.
\]
For every $t>0$, we have
\[
t+t^{-1}-s-s^{-1}
=(1-s^{-2})(t-s)
+s^{-2}\frac{(t-s)^2}{t}.
\]
Substituting $t=K_f$ into the preceding identity
proves \eqref{eq:exact-energy}.

Finally, the definition of $R_\varphi$ gives
\[
\Delta_\varphi(f)
=a\left(\int_D K_f\,dx-s|D|\right)
+\int_D R_\varphi(K_f)\,dx.
\]
The first term is nonnegative by the mean
distortion bound proved above, while the second
is nonnegative by the supporting-line property.
This proves \eqref{eq:deficit-split}.
\end{proof}

\begin{corollary}\label{cor:coercive}
Assume \eqref{eq:support} and \eqref{eq:quadratic}, and let $f$ and $u$ be as in
Proposition~\ref{prop:energy}. Then
\begin{equation*}
\int_P|Du|_{\HS}^2\,dy
\le
\max\left\{
\frac{1-s^{-2}}{a},
\frac{s^{-2}}{\kappa}
\right\}\Delta.
\end{equation*}
For the normalization \eqref{eq:periodic-normalization} we also have
\begin{equation*}
\|u\|_{W^{1,2}(P)}\le C\sqrt\Delta.
\end{equation*}
\end{corollary}

\begin{proof}
By \eqref{eq:deficit-split} and \eqref{eq:quadratic},
\[
a\left(\int_D K_f\,dx-s|D|\right)
+\kappa\int_D\frac{(K_f-s)^2}{K_f}\,dx\leq\Delta .
\]
Combining this inequality with \eqref{eq:exact-energy}, we obtain
\[
\int_P|Du|_{\HS}^2\,dy
\le
\max\left\{
\frac{1-s^{-2}}{a},
\frac{s^{-2}}{\kappa}
\right\}\Delta.
\]
The zero-trace or zero-mean Poincar\'e inequality gives
the asserted $W^{1,2}$ bound.
\end{proof}

\begin{lemma}\label{lem:local-quadratic}
Let $\varphi$ be convex on $[1,\infty)$, $s>1$, and $a\in\partial\varphi(s)$.
If $R_\varphi(t)\ge b_0(t-s)^2$ for $|t-s|\le\rho$, where $b_0>0$ and $0<\rho<s-1$, then \eqref{eq:quadratic} holds.
\end{lemma}

\begin{proof}
Since $a\in\partial\varphi(s)$, the function
$R_\varphi$ is convex, nonnegative, and
vanishes at $s$.
For $|t-s|\le\rho$, we have $t\ge1$, and hence
\[
R_\varphi(t)\ge b_0(t-s)^2
\ge b_0\frac{(t-s)^2}{t}.
\]
For $t\ge s+\rho$, convexity gives
\[
\begin{aligned}
R_\varphi(t)
\ge\frac{t-s}{\rho}R_\varphi(s+\rho)\ge b_0\rho(t-s)\ge b_0\rho\frac{(t-s)^2}{t}.
\end{aligned}
\]
Similarly, for $1\le t\le s-\rho$,
\[
\begin{aligned}
R_\varphi(t)
\ge\frac{s-t}{\rho}R_\varphi(s-\rho)\ge b_0\rho(s-t)\ge\frac{b_0\rho}{s-1}
\frac{(t-s)^2}{t},
\end{aligned}
\]
where the last inequality follows from
$(s-t)^2/t\le(s-1)(s-t)$.

Thus  \eqref{eq:quadratic} holds with
\[
\kappa=b_0\min\left\{
1,\rho,\frac{\rho}{s-1}
\right\}>0.
\]
\end{proof}

In particular, if $\varphi$ is $C^2$ near $s$ and
$\varphi''(s)>0$, then Taylor's formula gives
\[
R_\varphi(t)
\ge \frac{\varphi''(s)}4(t-s)^2
\]
for $t$ sufficiently close to $s$.
Moreover, since $\varphi$ is nondecreasing and
$\varphi''(s)>0$, we have $\varphi'(s)>0$.
Thus Lemma~\ref{lem:local-quadratic} applies with
$a=\varphi'(s)$.

\subsection{A weighted Jacobian identity}

Changing variables by $h=\ell_B+u+c$ in the integral of the forward error introduces the Jacobian weight
\begin{equation*}
J_h=\det(B+Du)=\det B+\cof B:Du+\det Du.
\end{equation*}
Here $\operatorname{cof}B=(\det B)B^{-T}$
is the cofactor matrix of $B$, and
$
M:N=\operatorname{tr}(M^TN)
$
denotes the Hilbert--Schmidt inner
product of matrices.

If $P$ is a fundamental parallelogram
of a lattice $\Lambda$, we denote by
$W_{\mathrm{per}}^{1,2}(P;\mathbb R^2)$
the restrictions to $P$ of
$\Lambda$-periodic mappings in
$W_{\mathrm{loc}}^{1,2}
(\mathbb R^2;\mathbb R^2)$.

\begin{lemma}\label{lem:null}
Suppose that $P\subset\R^2$ is a bounded Lipschitz domain and
$
u\in W_0^{1,2}(P;\R^2)\cap L^\infty(P;\R^2);
$
or that $P$ is a fundamental parallelogram of a lattice and
$
u\in W_{\per}^{1,2}(P;\R^2)\cap L^\infty(P;\R^2).
$
Then, for every continuous function $G:\R^2\to\R$,
\begin{equation}\label{eq:weighted-null}
\int_PG(u)\det Du\,dy=0.
\end{equation}
\end{lemma}

\begin{proof}
We first assume that $G\in C^1(\mathbb R^2)$
and that $u$ is smooth, with compact support
in the zero-boundary case. Define
\[
R(a,b)=\int_0^a G(t,b)\,dt.
\]
The chain rule gives
\[
\begin{aligned}
G(u)\det Du
=\partial_1\bigl(R(u)\partial_2u_2\bigr)-\partial_2\bigl(R(u)\partial_1u_2\bigr).
\end{aligned}
\]
Integrating over $\mathbb R^2$ in the
compactly supported case, or over $P$
in the periodic case, gives zero.
Indeed, the boundary terms vanish in the
first case and cancel on opposite sides
in the second. Uniform approximation
extends the identity to continuous $G$
when $u$ is smooth.

Now let $u$ satisfy the assumptions of the lemma.
In the zero-boundary case, extend $u$ by zero to $\R^2$;
in the periodic case, extend $u$ periodically.
Let $u_\varepsilon$ denote the corresponding mollifications.
In the zero-boundary case, $u_\varepsilon$ has compact
support in a fixed bounded neighborhood of $\overline P$.
Thus, by the smooth case,
\[
\int_{\R^2}G(u_\varepsilon)\det Du_\varepsilon\,dy=0.
\]
Similarly, in the periodic case,
\[
\int_P G(u_\varepsilon)\det Du_\varepsilon\,dy=0.
\]
The approximations $u_\varepsilon$ are uniformly bounded
and converge strongly in $W^{1,2}(\R^2)$ in the zero-boundary
case and in $W^{1,2}(P)$ in the periodic case.
Passing to a subsequence, we may also assume that
$u_\varepsilon\to u$ almost everywhere.

Using the inequality
\[
|\det M-\det N|
\le C(|M|_{\HS}+|N|_{\HS})|M-N|_{\HS},
\]
we obtain from the Cauchy--Schwarz inequality that
\[
\|\det Du_\varepsilon-\det Du\|_{L^1}
\longrightarrow0.
\]
Since $G$ is continuous and the approximations are uniformly
bounded, $G(u_\varepsilon)$ is uniformly bounded and converges
almost everywhere to $G(u)$. Therefore,
\[
\begin{aligned}
&\|G(u_\varepsilon)\det Du_\varepsilon
-G(u)\det Du\|_{L^1}\\
&\qquad\qquad\qquad\le
C\|\det Du_\varepsilon-\det Du\|_{L^1}
+\int |G(u_\varepsilon)-G(u)|\,|\det Du|\,dy
\longrightarrow0
\end{aligned}
\]
by dominated convergence.
Here the norms and integrals are taken over $\R^2$
in the zero-boundary case and over $P$ in the periodic case.

Passing to the limit in the identities for $u_\varepsilon$
gives the desired conclusion in the periodic case.
In the zero-boundary case, we have
\[
\int_{\R^2}G(u)\det Du\,dy=0.
\]
Since $Du=0$ almost everywhere outside $P$, this reduces to
\[
\int_P G(u)\det Du\,dy=0.
\]
This proves \eqref{eq:weighted-null} in both cases.
\end{proof}

Taking $G\equiv1$ and using $\int_PDu=0$ gives $\int_PJ_h=\det B\,|P|$, equal to $|\Omega|$ for full boundary data and $|Q|$ in the periodic case.

The preceding lemma allows us to eliminate the quadratic
Jacobian term in the change-of-variables formula.

\begin{proposition}\label{prop:transfer-identity}
With $u$ and $b$ as in \eqref{eq:periodic-normalization}, every continuous nonnegative $\Phi:\R^2\to[0,\infty)$ satisfies
\[
\int_D\Phi(f-\ell_A-b)\,dx
=\int_P\Phi(-Au)\bigl(\det B+\cof B:Du\bigr)\,dy .
\]
\end{proposition}
\begin{proof}
From $h\circ f=\mathrm{id}$ and \eqref{eq:periodic-normalization} we obtain
\begin{equation}\label{eq:periodic-error-identity}
 f-\ell_A-b=-Au\circ f,\qquad h-\ell_B+Bb=u.
\end{equation}
For full affine boundary values the area formula for $h:P\to\Omega$ gives the desired change of variables directly. In the periodic case $x\mapsto\Phi(f(x)-Ax-b)$ is $\Lambda_0$-periodic. Thus
\[
\begin{aligned}
 \int_Q\Phi(f-\ell_A-b)\,dx
 &=\int_{h(P_0)}\Phi(f-\ell_A-b)\,dx\\
 &=\int_{P_0}\Phi(-Au)J_h\,dy
 =\int_P\Phi(-Au)J_h\,dy .
\end{aligned}
\]
The first equality uses \eqref{eq:cell-replace} and $|Q\mathbin{\triangle}Q_0|=0$. The second follows from the area formula for $h$ and $f\circ h=\mathrm{id}$, and the last from $|P\mathbin{\triangle}P_0|=0$.

In both cases $Dh=B+Du$. Expanding the determinant and using Lemma~\ref{lem:null} gives
\[
\begin{aligned}
 J_h&=\det B+\cof B:Du+\det Du,\\
 \int_P\Phi(-Au)J_h\,dy
 &=\int_P\Phi(-Au)(\det B+\cof B:Du)\,dy
   +\underbrace{\int_P\Phi(-Au)\det Du\,dy}_{=\,0}.
\end{aligned}
\]
\end{proof}

\subsection{Finite \texorpdfstring{$L^p$}{Lp} and exponential estimates}

The planar Sobolev inequality with explicit dependence on
the integrability exponent yields exponential integrability
of Trudinger--Moser type \cite{Moser}.
Combining this inequality with
Proposition~\ref{prop:transfer-identity}, we obtain
the corresponding estimates for the forward mapping.

\begin{lemma}\label{lem:sobolev}
Let $P\subset\R^2$ be a bounded Lipschitz domain.
There exists $C_P>0$ such that, for every $2\le q<\infty$ and
$v\in W_0^{1,2}(P;\R^2)$,
\begin{equation*}
\|v\|_{L^q(P)}\le C_P\sqrt q\,\|Dv\|_{L^2(P)}.
\end{equation*}
If $P$ is a fundamental parallelogram, then the same Sobolev estimate also holds for
periodic $W^{1,2}$ mappings satisfying $\int_Pv=0$.
\end{lemma}

\begin{proof}
For scalar $v\in C_c^\infty(P)$ extend $v$ by zero. The planar gradient representation gives $|v|\le (2\pi)^{-1}k*|Dv|$ on $P$, where $k(z)=|z|^{-1}\mathbf1_{\{|z|\le R\}}$ and $R>\operatorname{diam}P$. Take $r=2q/(q+2)$, so $1+1/q=1/2+1/r$. Polar integration gives
\[
 \|k\|_r=\left(\frac{2\pi R^{2-r}}{2-r}\right)^{1/r}
 \le C_R\sqrt q ,
\]
since $2-r=4/(q+2)$, $1/r=1/2+1/q$, and $(q+2)^{1/q}$ is bounded for $q\ge2$. Young's inequality, density and componentwise application give the zero-trace estimate.

For a periodic $v$ of mean zero, extend $v$ periodically and choose a fixed smooth cutoff $\chi=1$ near $\overline P$, supported in a bounded domain meeting finitely many translates of $P$. The zero-trace estimate applied to $\chi v$ gives
\[
 \|v\|_{L^q(P)}\le C_P\sqrt q\,
 \bigl(\|Dv\|_{L^2(P)}+\|v\|_{L^2(P)}\bigr).
\]
The periodic Poincar\'e inequality absorbs the last term.
\end{proof}

\begin{proposition}\label{prop:norm-transfer}
With the normalization \eqref{eq:periodic-normalization}, write $e=f-\ell_A-b$.
If $\|Du\|_{L^2(P)}\le1$, then there exists a constant $C$, depending only on the domain and $A$,
such that, for every $2\le p<\infty$,
\begin{equation}\label{eq:norm-transfer}
\|e\|_{L^p(D)}
\le C\sqrt p\,\|Du\|_{L^2(P)}.
\end{equation}
If, moreover, $0<\|Du\|_{L^2(P)}\le1$, there exist
$\gamma,C>0$, depending only on the same parameters, such that
\begin{equation*}
\int_D\exp\left(
\gamma\frac{|e|^2}{\|Du\|_{L^2(P)}^2}
\right)\,dx\le C.
\end{equation*}
\end{proposition}

\begin{proof}
Taking $\Phi(v)=|v|^p$ in
Proposition~\ref{prop:transfer-identity},
we obtain
\[
\begin{aligned}
\|e\|_{L^p(D)}^p
&=\det B\int_P|Au|^p\,dy
 +\int_P|Au|^p\,\cof B:Du\,dy\\
&\le C_A^p\left(
\|u\|_{L^p(P)}^p
+\|u\|_{L^{2p}(P)}^p
 \|Du\|_{L^2(P)}
\right)\\
&\le (C\sqrt p)^p\|Du\|_{L^2(P)}^p
\left(1+\|Du\|_{L^2(P)}\right).
\end{aligned}
\]
Here we used Lemma~\ref{lem:sobolev} with exponents $p$ and $2p$,
and the constants are independent of $p$.
Since $\|Du\|_{L^2(P)}\le1$, taking
the $p$th root proves
\eqref{eq:norm-transfer}.

Next, suppose that $\|Du\|_{L^2(P)}>0$.
Expanding the exponential and applying
monotone convergence, we obtain
\[
\begin{aligned}
\int_D\exp\left(
\gamma\frac{|e|^2}{\|Du\|_{L^2(P)}^2}
\right)\,dx&=|D|+
\sum_{k=1}^{\infty}
\frac{\gamma^k}{k!\|Du\|_{L^2(P)}^{2k}}
\|e\|_{L^{2k}(D)}^{2k}\\
&\le |D|+
\sum_{k=1}^{\infty}
\frac{(2C^2\gamma)^k k^k}{k!}\le |D|+
\sum_{k=1}^{\infty}
(2\mathrm e C^2\gamma)^k,
\end{aligned}
\]
where we used \eqref{eq:norm-transfer}
with $p=2k$ and
$k!\ge(k/\mathrm e)^k$.
Choosing
$0<\gamma<(2\mathrm e C^2)^{-1}$
gives the exponential bound.
\end{proof}

\section{Stability estimates and boundary normalization}\label{sec:stability}
In this section, we establish stability estimates under
different boundary conditions and normalizations.
We first derive a logarithmic estimate for the uniform norm.

\subsection{Logarithmic control of the uniform norm}

\begin{lemma}\label{lem:endpoint}
Let $B\in GL(2,\R)$ and $M_0>0$.
Suppose that $F:\R^2\to\R^2$ is a homeomorphism of the form
\[
F(y)=By+v(y),\qquad
v\in C(\R^2;\R^2)\cap W_{\mathrm{loc}}^{1,2}(\R^2;\R^2).
\]
Assume that, for some $E\in(0,1/16]$ and every $y_0\in\R^2$,
\begin{equation*}
\int_{B(y_0,2)}
\bigl(|v|^2+|Dv|_{\HS}^2\bigr)\,dy\le M_0E.
\end{equation*}
Then there is a constant $C>0$ depending only on $B,M_0$ such that
\begin{equation*}
\|v\|_{L^\infty(\R^2)}
\le C\sqrt{E\log\frac{\mathrm e}{E}}.
\end{equation*}
\end{lemma}

\begin{proof}
Fix $y_0\in\R^2$ and define the circular mean
\[
m(t)=\frac1{2\pi}\int_0^{2\pi}
v\bigl(y_0+t(\cos\theta,\sin\theta)\bigr)
\,d\theta.
\]
Since $F$ is an open mapping, the function
$\xi\cdot F$ has no interior local maximum
for any unit vector $\xi$. Hence, for
$0<r<2$,
\[
\xi\cdot F(y_0)
\le \max_{z\in\partial B(y_0,r)}
\xi\cdot F(z).
\]
If $v(y_0)\ne0$, choose
$\xi=v(y_0)/|v(y_0)|$. Since $F(y)=By+v(y)$,
we obtain
\[
\begin{aligned}
|v(y_0)|
\le r\|B\|_{\op}
+\max_{z\in\partial B(y_0,r)}\xi\cdot v(z)\le r\|B\|_{\op}+|m(r)|
+\sup_{z\in\partial B(y_0,r)}
|v(z)-m(r)|.
\end{aligned}
\]
The same inequality holds when $v(y_0)=0$.

By Sobolev slicing, the restriction of $v$
to almost every circle belongs to
$W^{1,2}(\mathbb S^1)$, and $m$ is locally
absolutely continuous on $(0,2)$. Moreover,
\[
|m'(t)|^2
\le\frac1{2\pi}\int_0^{2\pi}
\left|
\partial_t v\bigl(y_0+t(\cos\theta,\sin\theta)\bigr)
\right|^2\,d\theta
\]
for almost every $t\in(0,2)$.
Consequently, for $0<r<R<2$,
the Cauchy--Schwarz inequality gives
\[
\begin{aligned}
|m(R)-m(r)|
&\le
\left(\int_r^R t|m'(t)|^2\,dt\right)^{1/2}
\left(\log\frac Rr\right)^{1/2}\\
&\le
\left(\frac1{2\pi}
\int_{B(y_0,R)\setminus B(y_0,r)}
|Dv|_{\HS}^2\,dy\right)^{1/2}
\left(\log\frac Rr\right)^{1/2}.
\end{aligned}
\]
By the local energy bound,
\[
\int_{\sqrt E}^{2\sqrt E}
\int_{\partial B(y_0,t)}
|Dv|_{\HS}^2\,d\sigma\,dt
\le M_0E.
\]
Hence there exists $r\in(\sqrt E,2\sqrt E)$
such that the circular trace belongs to $W^{1,2}$
and
\[
\int_{\partial B(y_0,r)}
|Dv|_{\HS}^2\,d\sigma
\le M_0\sqrt E.
\]
Consequently,
\[
r\int_{\partial B(y_0,r)}
|Dv|_{\HS}^2\,d\sigma
\le 2M_0E.
\]
The one-dimensional Sobolev inequality
on the circle then yields
\[
\begin{aligned}
\sup_{z\in\partial B(y_0,r)}
|v(z)-m(r)|\le (2\pi r)^{1/2}
\left(\int_{\partial B(y_0,r)}
|Dv|_{\HS}^2\,d\sigma\right)^{1/2}
\le C\sqrt E.
\end{aligned}
\]
At the outer scale,
\[
 \int_1^2\int_{\partial B(y_0,t)}|v|^2\,d\sigma\,dt\le M_0E .
\]
Choose $R\in(1,2)$ with $\int_{\partial B(y_0,R)}|v|^2\,d\sigma\le M_0E$. By Cauchy--Schwarz and the comparison of circular means,
\[
\begin{aligned}
 |m(R)|&\le (2\pi R)^{-1/2}\|v\|_{L^2(\partial B(y_0,R))}\le C\sqrt E,\\
 |m(r)|&\le |m(R)|+|m(R)-m(r)|
          \le C\sqrt E+C\sqrt{E\log(R/r)} .
\end{aligned}
\]
Substituting the oscillation bound and using $\sqrt E<r<2\sqrt E$, $R<2$, we conclude that
\[
 |v(y_0)|\le r\|B\|_{\op}+|m(r)|+C\sqrt E
 \le C\sqrt{E\log(\mathrm e/E)} .
\]
The constant is independent of $y_0$.
\end{proof}

\subsection{Full affine boundary values and periodic mappings}

\begin{proof}[Upper bounds in Theorems~\ref{thm:full}\textup{(ii)} and~\ref{thm:periodic}]
Use the normalization \eqref{eq:periodic-normalization}, so that $b=0$ for full affine boundary values. Proposition~\ref{prop:energy} and Corollary~\ref{cor:coercive} give
\[
 \Delta\ge0,\qquad \|u\|_{W^{1,2}(P)}^2\le C_0\Delta .
\]
If $\Delta=0$, then $u=0$ and \eqref{eq:periodic-error-identity} gives $f=\ell_A+b$. Conversely, every such admissible affine map has zero deficit. Take $\Delta_0=\min\{1/16,1/C_0\}$. For $0<\Delta\le\Delta_0$, Proposition~\ref{prop:norm-transfer} gives
\[
 \|f-\ell_A-b\|_{L^p(D)}
 \le C\sqrt p\,\|Du\|_{L^2(P)}
 \le C\sqrt{p\Delta}\qquad (2\le p<\infty).
\]
For $1\le p<2$, H\"older's inequality bounds the error by $|D|^{1/p-1/2}$ times its $L^2$ norm.

To apply Lemma~\ref{lem:endpoint}, we construct a plane homeomorphism of the form $By+v(y)$. For full boundary values, extend $u$ by zero off $P$ and denote the extension by $v$. Its zero trace gives $\|v\|_{W^{1,2}(\R^2)}=\|u\|_{W^{1,2}(P)}$. Since $h$ maps $\overline P$ homeomorphically onto $\overline\Omega$ and agrees with $\ell_B$ on $\partial P$, the map $By+v(y)$ equals $h$ on $\overline P$ and $\ell_B$ on its complement. These pieces and their inverses agree on the common boundary, so the extension is a homeomorphism. For periodic data take $v=u$. Then $By+v(y)=h(y)-c$ is already a plane homeomorphism, and each disk of radius $2$ meets at most $N_\Lambda$ translates of the fixed cell $P$.

In either case we have
\[
 \int_{B(y_0,2)}\bigl(|v|^2+|Dv|_{\HS}^2\bigr)\,dy
 \le M_0\Delta \qquad (y_0\in\R^2),
\]
with $M_0=C_0$ for full boundary values and $M_0=N_\Lambda C_0$ for periodic data. Lemma~\ref{lem:endpoint}, with $E=\Delta$, gives $\|v\|_\infty\le C\sqrt{\Delta\log(\mathrm e/\Delta)}$. By \eqref{eq:periodic-error-identity}, the inverse error is $u$ and the forward error is $-Au\circ f$. In the periodic case the supremum of $u$ on $\R^2$ equals its supremum on $P$. This proves both uniform estimates.

In the periodic case, if $f(0)=0$, continuity on
$\overline Q$ gives
\[
 |b|\le\|f-\ell_A-b\|_{L^\infty(Q)},\qquad
 \|f-\ell_A\|_{L^\infty(Q)}\le2\|f-\ell_A-b\|_{L^\infty(Q)} .
\]
Integration on $\partial Q$, whose length is $2(\ell+1)$, gives \eqref{eq:pinned}. Integration on $Q$ gives the uncentered finite-$L^p$ bound. Proposition~\ref{prop:periodic-examples} supplies the matching boundary examples.
\end{proof}

\begin{corollary}\label{cor:exp}
Under the hypotheses of Theorem~\ref{thm:full}\textup{(ii)} or Theorem~\ref{thm:periodic}, take $D,b$ as in Proposition~\ref{prop:transfer-identity} and write $e=f-\ell_A-b$. There exist $\gamma,C>0$, depending only on the fixed data, such that for $0<\Delta\le\Delta_0$,
\begin{equation}\label{eq:main-exp}
 \int_D\exp\!\left(\gamma |e|^2/\Delta\right)\,dx\le C .
\end{equation}
Consequently, for every $t>0$,
\[
 |\{x\in D:|e(x)|>t\}|\le C\exp(-\gamma t^2/\Delta).
\]
\end{corollary}
\begin{proof}
By Corollary~\ref{cor:coercive}, $\|Du\|_2^2\le C_0\Delta$. If $Du=0$, then $u=0$ by normalization and hence $e=0$. Otherwise Proposition~\ref{prop:norm-transfer} gives \eqref{eq:main-exp} upon taking $\gamma$ sufficiently small. Restricting the integral to $\{|e|>t\}$ gives the tail bound.
\end{proof}

\subsection{Paired boundary data and point normalization}\label{subsec:paired}

The following lemma provides a periodic extension for
mappings with the paired boundary conditions considered
in \cite{BBM}.

\begin{lemma}\label{lem:extension}
Let $g:\overline Q\to\mathbb R^2$
be a topological embedding whose
restriction to $Q$ is orientation-preserving.
Suppose that
\begin{equation}\label{eq:paired-edges}
\begin{aligned}
g(x,1)&=g(x,0)+A(0,1),
&&0\le x\le\ell,\\
g(\ell,y)&=g(0,y)+A(\ell,0),
&&0\le y\le1.
\end{aligned}
\end{equation}
Then $g$ admits a unique extension
to an orientation-preserving
homeomorphism $F:\mathbb R^2\to\mathbb R^2$
satisfying
\[
F(x+\lambda)=F(x)+A\lambda,
\qquad \lambda\in\Lambda_0.
\]
If $g\in W^{1,1}(Q;\mathbb R^2)$,
then $F\in W^{1,1}_{\mathrm{loc}}
(\mathbb R^2;\mathbb R^2)$.
If, in addition, $g$ has finite
distortion, then so does $F$,
and $K_F$ is $\Lambda_0$-periodic.
\end{lemma}

\begin{proof}
For $\lambda\in\Lambda_0$ set
\[
 F(x)=g(x-\lambda)+A\lambda\qquad(x\in\overline Q+\lambda).
\]
The paired values \eqref{eq:paired-edges} agree on common edges and vertices, so $F$ is continuous and equivariant. The periodic difference $F-\ell_A$ is bounded, say by $M$. Thus $|F(x)|\ge\sigma_{\min}(A)|x|-M$, and $F$ is proper. Each fiber is finite, since it meets only finitely many closed cells and $F$ is injective on each one.

Fix $y\in\R^2$. Choose $R$ so that $\sigma_{\min}(A)R>M+|y|$. The fiber lies in $B(0,R)$, and the homotopy $\ell_A+t(F-\ell_A)$, $0\le t\le1$, avoids $y$ on $\partial B(0,R)$. Since $\det A>0$, this gives
\[
 \deg(F,B(0,R),y)=\deg(\ell_A,B(0,R),y)=1 .
\]

It remains to see that points on the cell boundaries also have positive local degree. The images of these boundaries form a locally finite union $\mathcal S$ of translates of the Jordan curve $g(\partial Q)$, so $\mathcal S$ is closed and has empty interior. For $x\in F^{-1}(y)$ take a ball $U$ about $x$ whose closure contains no other point of the fiber. The degree on $U$ is constant in a neighborhood $V$ of $y$ disjoint from $F(\partial U)$. Choose an open cell $C$ with $x\in\overline C$. The set $F(U\cap C)$ is open and has $y$ in its closure. Hence $V\cap F(U\cap C)$ contains a point $y'\notin\mathcal S$. Every preimage of $y'$ lies inside a cell, where $F$ is an orientation-preserving local homeomorphism, and at least one lies in $U$. Additivity gives
\[
 \deg(F,U,y)=\deg(F,U,y')=\#\bigl(F^{-1}(y')\cap U\bigr)\ge1 .
\]
The global degree is the sum of these positive integers. Since it equals one, each $y$ has exactly one preimage. Thus $F$ is a proper continuous bijection, hence a homeomorphism, and its local degree is one. Equivariance determines the extension uniquely.

If $g\in W^{1,1}(Q;\R^2)$, the translated Sobolev traces agree on adjacent cells. Gluing on the finitely many cells meeting any given compact set gives $F\in W^{1,1}_{\mathrm{loc}}$. If $g$ has finite distortion, the area inequality gives $\int_Q J_g\le |g(Q)|<\infty$. Off the source grid, which has measure zero, $DF$ and $J_F$ are translates of $Dg$ and $J_g$. Therefore $J_F\in L^1_{\mathrm{loc}}$, $F$ has finite distortion, and $K_F$ is $\Lambda_0$-periodic almost everywhere.
\end{proof}
Conversely, restricting an equivariant plane
homeomorphism to $\overline Q$ gives
\eqref{eq:paired-edges}.
If $g(0)=0$, its extension satisfies
$F(\lambda)=A\lambda$ for every $\lambda\in\Lambda_0$.
Under the distortion and energy assumptions of
Theorem~\ref{thm:periodic}, the preceding lemma
therefore yields the following result.

\begin{corollary}\label{cor:pinned}
Let $g$ satisfy the assumptions of Lemma~\ref{lem:extension}, have finite energy and finite distortion in $W^{1,1}(Q)$, and satisfy $g(0)=0$. Assume \eqref{eq:support} and \eqref{eq:quadratic}. If $0<\Delta=\int_Q\varphi(K_g)\,dx-|Q|\varphi(s)\le\Delta_0$, then \eqref{eq:pinned} holds on $\overline Q$ with $g$ in place of $f$. In particular, for $1\le p<\infty$,
\[
 \|g-\ell_A\|_{L^p(Q)}\le C |Q|^{1/p}\sqrt{\Delta\log(\mathrm e/\Delta)} .
\]
\end{corollary}

\begin{proof}
The extension in Lemma~\ref{lem:extension} agrees with $g$ on $\overline Q$ and has the same cell deficit. Apply \eqref{eq:pinned} from Theorem~\ref{thm:periodic} and use $\|g-\ell_A\|_{L^p(Q)}\le |Q|^{1/p}\|g-\ell_A\|_{L^\infty(Q)}$.
\end{proof}

For fixed $1\le p<\infty$, the comparison map and the rate under \eqref{eq:support} and \eqref{eq:quadratic} are as follows. Section~\ref{sec:optimality} proves sharpness when $\varphi$ is $C^2$ near $s$.

\begin{center}
\begin{tabular}{@{}lll@{}}
\toprule
Boundary condition & Comparison map & $L^p$ rate \\
\midrule
Full affine trace & $\ell_A$ & $\sqrt\Delta$ \\
Periodic, modulo translations & $\ell_A+b$ & $\sqrt\Delta$ \\
Periodic, $f(0)=0$ & $\ell_A$ & $\sqrt{\Delta\log(\mathrm e/\Delta)}$ \\
\bottomrule
\end{tabular}
\end{center}

\subsection{Square-root stability under convexity}

\begin{proof}[Proof of Theorem \ref{thm:full}\textup{(i)}]
By \eqref{eq:support}, finite energy implies
$K_f\in L^1(\Omega)$. Let $h=f^{-1}$,
$u=h-\ell_B$, and set
\[
e_0=\int_\Omega K_f\,dx-s|\Omega|.
\]
By Lemma~\ref{lem:inverse} and the boundary
condition,
\[
u\in W_0^{1,2}(P;\R^2)
\cap C(\overline P;\R^2),
\qquad
\int_P\|Dh\|_{\op}^2\,dy
=\int_\Omega K_f\,dx.
\]
Since \eqref{eq:deficit-split} gives
$0\le e_0\le\Delta/a$, it suffices to prove
\[
\|f-\ell_A\|_{L^2(\Omega)}^2
\le C_{\Omega,A}e_0.
\]
After orientation-preserving orthogonal
changes of coordinates in the source
and target, and relabelling the transformed
domains and mappings, we may assume that
\[
B=\operatorname{diag}(\beta_1,\beta_2),
\qquad
A=\operatorname{diag}(\beta_1^{-1},
\beta_2^{-1}),
\]
where $\beta_1>\beta_2>0$ and
$s=\beta_1/\beta_2$.
Let $e_1=(1,0)^T$.
For every $2\times2$ matrix $M$,
\[
\|M\|_{\op}^2
\ge\frac12\bigl(
|Me_1|^2+|M^{\mathsf T}e_1|^2
\bigr).
\]
Applying this inequality to $Dh=B+Du$
gives
\[
\|Dh\|_{\op}^2
\ge
(\beta_1+\partial_1u_1)^2
+\frac12|\partial_1u_2|^2
+\frac12|\partial_2u_1|^2.
\]
Since $\int_P\partial_1u_1\,dy=0$
and $\beta_1^2|P|=s|\Omega|$,
integration yields
\begin{equation}\label{eq:lowp-directional}
\int_P\left(
|\partial_1u_1|^2
+\frac12|\partial_1u_2|^2
+\frac12|\partial_2u_1|^2
\right)\,dy
\le e_0.
\end{equation}
In particular,
\[
\|\partial_1u\|_{L^2(P)}^2\le2e_0,
\qquad
\|\partial_2u_1\|_{L^2(P)}^2\le2e_0.
\]
To control $u$, extend it by zero to
$W^{1,2}(\R^2;\R^2)$. Since $P$ is bounded,
the one-dimensional Poincar\'e inequality
on horizontal slices, followed by
Fubini's theorem, gives
\[
\|u\|_{L^2(P)}^2
\le C_P\|\partial_1u\|_{L^2(P)}^2
\le2C_Pe_0.
\]
Moreover, since $h(y)$ and $By$ both
belong to $\Omega$,
\[
\|u\|_{L^\infty(P)}
\le\operatorname{diam}\Omega.
\]
For the forward error, Proposition~\ref{prop:transfer-identity} gives
\[
\begin{aligned}
\int_\Omega|f-\ell_A|^2\,dx
={}\beta_1\beta_2
\int_P|Au|^2\,dy+\beta_2\int_P
|Au|^2\partial_1u_1\,dy+\beta_1\int_P
|Au|^2\partial_2u_2\,dy.
\end{aligned}
\]
The term containing $\partial_2u_2$ involves the one derivative missing from \eqref{eq:lowp-directional}. The zero trace of $u$ allows us to eliminate it by integration by parts.

Since $u\in W_0^{1,2}(P;\R^2)\cap
L^\infty(P;\R^2)$, the functions
$u_1^3$, $u_2^3$, and $u_1^2u_2$
belong to $W_0^{1,2}(P)$. Thus
\[
\int_Pu_1^2\partial_1u_1\,dy=0,
\qquad
\int_Pu_2^2\partial_2u_2\,dy=0,
\qquad
\int_Pu_1^2\partial_2u_2\,dy
=-2\int_Pu_1u_2\partial_2u_1\,dy.
\]
Substituting
\[
|Au|^2
=\frac{u_1^2}{\beta_1^2}
+\frac{u_2^2}{\beta_2^2}
\]
into the forward-error identity,
we obtain
\begin{equation}\label{eq:lowp-forward-identity}
\begin{aligned}
\int_\Omega|f-\ell_A|^2\,dx
={}\beta_1\beta_2
\int_P|Au|^2\,dy+\frac1{\beta_2}
\int_Pu_2^2\partial_1u_1\,dy-\frac2{\beta_1}
\int_Pu_1u_2\partial_2u_1\,dy.
\end{aligned}
\end{equation}
Since
$
\beta_1\beta_2|Au|^2\le s|u|^2,
$
the uniform bound for $u$ and the
Cauchy--Schwarz inequality give
\[
\begin{aligned}
\int_\Omega|f-\ell_A|^2\,dx
\le{}&s\|u\|_{L^2(P)}^2+C_{\Omega,A}\|u\|_{L^2(P)}
\bigl(
\|\partial_1u_1\|_{L^2(P)}
+\|\partial_2u_1\|_{L^2(P)}
\bigr).
\end{aligned}
\]
By \eqref{eq:lowp-directional} and the horizontal Poincar\'e estimate, each $L^2$ norm on the right is at most $C_{\Omega,A}\sqrt{e_0}$. We conclude that
\[
\|f-\ell_A\|_{L^2(\Omega)}^2
\le C_{\Omega,A}e_0
\le\frac{C_{\Omega,A}}a\,
\Delta_\varphi(f).
\]
In particular $\Delta_\varphi(f)\ge0$. If it vanishes, the estimate gives $f=\ell_A$ almost everywhere, hence everywhere by continuity. Conversely, $\Delta_\varphi(\ell_A)=0$ by definition. H\"older's inequality gives the remaining estimates for $1\le p\le2$.
\end{proof}

Since $|f(x)-Ax|\le\operatorname{diam}P$,
the preceding estimate also gives
\[
\begin{aligned}
\|f-\ell_A\|_{L^p(\Omega)}^p
&\le(\operatorname{diam}P)^{p-2}
\|f-\ell_A\|_{L^2(\Omega)}^2\le C_p\Delta
\end{aligned}
\]
for $2<p<\infty$. Consequently,
\[
\|f-\ell_A\|_{L^p(\Omega)}
\le C_p\Delta^{1/p}.
\]

For periodic data the linear density also has a positive supporting slope, yet admits nonaffine minimizers. The following smooth variant of \cite[Example~2.1]{BBM} has positive $L^2$ distance from every translate of $\ell_A$.

\begin{example}\label{ex:periodic-linear}
Let $Q=(0,1)^2$,
$A=\operatorname{diag}(k,1)$ with $k>1$,
and $\varphi(t)=t$.
For $0<|\varepsilon|<k-1$, define
\[
f_\varepsilon(x_1,x_2)
=
\left(
kx_1+\frac{\varepsilon}{2\pi}
\sin(2\pi x_1),\,x_2
\right).
\]
Since
\[
Df_\varepsilon(x)
=
\operatorname{diag}
\bigl(k+\varepsilon\cos(2\pi x_1),1\bigr)
\]
and $k-|\varepsilon|>1$,
the mapping $f_\varepsilon$ is an
orientation-preserving bi-Lipschitz
homeomorphism of $\R^2$.
It satisfies \eqref{eq:equivariance}
and $f_\varepsilon(0)=0$.
Moreover,
\[
K_{f_\varepsilon}(x)
=k+\varepsilon\cos(2\pi x_1),
\]
and hence
\[
\Delta_\varphi(f_\varepsilon)
=\int_Q(K_{f_\varepsilon}-k)\,dx=0.
\]
On the other hand, since
$f_\varepsilon-\ell_A$ has zero mean on $Q$,
\[
\begin{aligned}
&\inf_{d\in\R^2}
\|f_\varepsilon-\ell_A-d\|_{L^2(Q)}^2=
\frac{\varepsilon^2}{4\pi^2}
\int_0^1\sin^2(2\pi x_1)\,dx_1=\frac{\varepsilon^2}{8\pi^2}>0.
\end{aligned}
\]
Thus the energy deficit does not control
the distance to affine maps, even modulo
translations, in the periodic class under
convexity alone.
\end{example}

\section{Optimality and finite-order regularity}\label{sec:optimality}
In this section, we establish the sharpness of the stability
estimates by constructing smooth perturbations of the inverse
affine map. We first compare the energy deficit with the
Dirichlet energy of the perturbation.

\subsection{Admissible perturbations and energy comparison}

\begin{lemma}\label{lem:taylor}
Assume \eqref{eq:support} and \eqref{eq:quadratic},
and suppose that $\varphi$ is $C^2$ near $s$.
Let $D=\Omega$ in the full-boundary case and $D=Q$
in the periodic case, and set $P=AD$.
Let $u:\R^2\to\R^2$ be Lipschitz, compactly supported
in $P$ in the former case and $\Lambda$-periodic
in the latter.
There exist constants $\eta,c,C>0$, depending only on
the fixed data, such that, whenever
$\|Du\|_{L^\infty(\R^2;\op)}\le\eta$,
the following conclusions hold.

\begin{enumerate}
\item[(i)]
The mapping $h_u=\ell_B+u$ is an orientation-preserving
bi-Lipschitz homeomorphism of $\R^2$, with bi-Lipschitz
constants independent of $u$.
Its inverse $f_u=h_u^{-1}$ is admissible in the
corresponding boundary class.

\item[(ii)]
The energy deficit satisfies
\begin{equation}\label{eq:taylor-comparison}
c\int_P|Du|_{\HS}^2\,dy
\le\Delta_\varphi(f_u)
\le C\int_P|Du|_{\HS}^2\,dy.
\end{equation}

\item[(iii)]
For each integer $k\ge1$, if $u$ is smooth and
$\|u\|_{C^k(\overline P)}$ is sufficiently small, then
\begin{equation}\label{hr-eq-inverse-cm}
\|f_u-\ell_A\|_{C^k(\overline D)}
+\|h_u-\ell_B\|_{C^k(\overline P)}
\le C_k\|u\|_{C^k(\overline P)}.
\end{equation}
\end{enumerate}
\end{lemma}

\begin{proof}
\textup{(i)}
Let
$
\sigma_{\min}(B)=\min_{|v|=1}|Bv|
=\frac{1}{\|A\|_{\op}}.
$
Choose $\eta>0$ sufficiently small that
$\eta<\sigma_{\min}(B)/2$.
Then, for every $y,z\in\R^2$,
\[
\begin{aligned}
|h_u(y)-h_u(z)|
\ge\bigl(\sigma_{\min}(B)-\eta\bigr)|y-z|\ge\tfrac12\sigma_{\min}(B)|y-z|.
\end{aligned}
\]
The corresponding upper Lipschitz bound
also holds uniformly.

To prove surjectivity, fix $x\in\R^2$.
The equation $h_u(y)=x$ is equivalent to
\[
y=Ax-Au(y).
\]
Since $\|A\|_{\op}\eta<1/2$,
the right-hand side defines a contraction.
Thus $h_u$ is a bi-Lipschitz homeomorphism
of $\R^2$.

The same argument applies to
$h_t(y)=By+tu(y)$ for $0\le t\le1$.
Since $h_0=\ell_B$ preserves orientation,
so does $h_u$.
Decreasing $\eta$ if necessary,
we obtain
\begin{equation}\label{eq:jac-uniform}
0<j_0\le J_{h_u}(y)\le j_1<\infty
\quad\text{for a.e. }y,
\end{equation}
where $j_0,j_1$ depend only on $A$.

If $u$ is compactly supported in $P$,
then $h_u=\ell_B$ outside $P$.
Global bijectivity and
$B(\R^2\setminus P)=\R^2\setminus\Omega$
give $h_u(P)=\Omega$ and
$f_u=\ell_A$ on $\partial\Omega$.
If $u$ is $\Lambda$-periodic, then
\[
h_u(y+A\lambda)=h_u(y)+\lambda,
\qquad \lambda\in\Lambda_0,
\]
so $f_u$ satisfies the required equivariance.

\textup{(ii)}
Put $W(M)=\varphi(K(M))\det M$. Since $K(B)=s>1$, the two singular values of $B$ are distinct, and $W$ is $C^2$ near $B$. Write $D=\Omega$ or $Q$ as appropriate. Since $K_{f_u}(h_u(y))=K_{h_u}(y)$ almost everywhere,
changing variables by $h_u$ and using \eqref{eq:cell-replace}
in the periodic case give
\[
\int_D\varphi(K_{f_u})\,dx
=\int_P W(B+Du)\,dy,\qquad
|D|\varphi(s)=|P|W(B).
\]
Compact support or periodicity gives $\int_P Du\,dy=0$, so the linear term integrates to zero. Taylor's formula with integral remainder yields
\[
\begin{aligned}
 \Delta_\varphi(f_u)
 &=\int_P\bigl[W(B+Du)-W(B)-DW(B):Du\bigr]\,dy\\
 &=\int_P\int_0^1(1-t)D^2W(B+tDu)[Du,Du]\,dt\,dy\le C\int_P |Du|_{\HS}^2\,dy .
\end{aligned}
\]
Here $C$ is uniform when $\|Du\|_\infty$ is small enough that the segments $B+tDu$ lie in a fixed compact neighborhood of $B$ on which $W$ is $C^2$.
The reverse bound in \eqref{eq:taylor-comparison}
follows from Corollary~\ref{cor:coercive}, since subtracting
the mean of $u$ in the periodic case does not change $Du$.

\textup{(iii)}
The inverse identity gives
\[
 f_u-\ell_A=-Au\circ f_u,\qquad
 Df_u-A=-A(Du\circ f_u)Df_u .
\]
These identities give the bounds through order one. For example, differentiating $h_u\circ f_u=\mathrm{id}$ twice gives
\[
 (B+Du\circ f_u)D^2 f_u
 =-(D^2u\circ f_u)[Df_u,Df_u].
\]
Both $Df_u$ and $(B+Du\circ f_u)^{-1}$ are uniformly bounded, hence $\|D^2 f_u\|_\infty\le C\|D^2u\|_\infty$. At order $2\le r\le k$ the leading term is $(B+Du\circ f_u)D^rf_u$. Each remaining term contains $D^ju$ for some $2\le j\le r$ and derivatives of $f_u$ of order at most $r-1$. Induction gives \eqref{hr-eq-inverse-cm}. For periodic data, each $D^ju$ is $\Lambda$-periodic,
and each $D^j(f_u-\ell_A)$ is $\Lambda_0$-periodic
for $0\le j\le k$. Thus the global suprema used above
equal the suprema on $\overline P$ and $\overline Q$,
respectively, which justifies \eqref{hr-eq-inverse-cm}
on the stated cells.
 For compactly supported perturbations the maps agree with the affine maps near the boundary.
\end{proof}

Fix a unit vector $\xi$ and write $u=\xi\psi$ with $\psi$ real-valued.
Let $D=\Omega$ for compact support and $D=Q$ for periodic data. Changing variables $x=h_u(y)$, and using \eqref{eq:cell-replace} in the periodic case, gives
\begin{equation}\label{hr-eq-forward-norm}
 \|f_u-\ell_A\|_{L^p(D)}^p
 =|A\xi|^p\int_P|\psi(y)|^pJ_{h_u}(y)\,dy
 \qquad(1\le p<\infty).
\end{equation}
By \eqref{eq:jac-uniform}, the last identity yields
\[
 |A\xi|\,j_0^{1/p}\|\psi\|_{L^p(P)}
 \le \|f_u-\ell_A\|_{L^p(D)}
 \le |A\xi|\,j_1^{1/p}\|\psi\|_{L^p(P)} .
\]
The comparison constants are uniform for $1\le p<\infty$. Taking essential suprema on the corresponding domains or periodic cells gives
\begin{equation}\label{hr-eq-forward-sup}
 \|f_u-\ell_A\|_\infty=|A\xi|\|\psi\|_\infty,
 \qquad
 \|h_u-\ell_B\|_\infty=\|\psi\|_\infty.
\end{equation}

\subsection{Proof of the sharpness theorem}\label{subsec:smooth-log}
\begin{proof}[Proof of Theorem~\ref{hr-thm-sharpness}]
\textup{(i)} Fix a unit vector $\xi$. To prove \eqref{hr-eq-fixed-p}, choose a nonzero $\psi\in C_c^\infty(P)$ and set $h_t=\ell_B+t\xi\psi$, $f_t=h_t^{-1}$. Since $\int_P|\nabla\psi|^2>0$, \eqref{eq:taylor-comparison} and \eqref{hr-eq-forward-norm} give
\begin{equation}\label{lem:smooth-scales}
 \Delta_\varphi(f_t)\asymp t^2,\qquad
 \|Dh_t-B\|_2=|t|\|\nabla\psi\|_2,\qquad
 \|f_t-\ell_A\|_p\asymp_p |t|.
\end{equation}
The inverse perturbation itself satisfies
\[
 \|h_t-\ell_B\|_{W^{1,2}(P)}
 =|t|\,\|\xi\psi\|_{W^{1,2}(P)}
 \asymp\sqrt{\Delta_\varphi(f_t)} .
\]
This proves both estimates in \eqref{hr-eq-fixed-p}. The $C^k$ errors are $O_k(|t|)$ by \eqref{hr-eq-inverse-cm}. For a nonconstant smooth periodic profile the same computation uses \eqref{eq:cell-replace} in the change of variables.

\textup{(ii)} We construct a smooth logarithmic perturbation
whose derivatives up to order $k$ tend uniformly to zero.
Choose a disk $\overline{B(y_*,R)}\subset P$ with $R<1/4$, and a radial cutoff
$\chi\in C_c^\infty(B(y_*,R))$ satisfying $0\le\chi\le1$ and $\chi=1$ on $B(y_*,R/2)$. For $0<\rho<R/4$, define
\begin{equation}\label{hr-eq-smooth-log}
 \psi_\rho(y)
 =\rho^{k+1}\chi(y)
   \log\frac1{\sqrt{|y-y_*|^2+\rho^2}},
 \qquad
 h_\rho(y)=By+\xi\psi_\rho(y),
 \qquad f_\rho=h_\rho^{-1}.
\end{equation}
The logarithmic factor is positive on the support of $\chi$ and maximal at $y_*$. Since $0\le\chi\le1$ and $\chi(y_*)=1$,
\[
 \|\psi_\rho\|_\infty
 =\rho^{k+1}\log(1/\rho).
\]
Scaling the function $-\frac12\log(1+|y|^2)$ shows that every derivative of positive order $j$ of the logarithmic factor is bounded by $C_j\rho^{-j}$. Derivatives of the cutoff are supported in a fixed annulus, where that factor and all its fixed-order derivatives are uniformly bounded. Consequently,
\begin{equation}\label{hr-eq-log-derivatives}
 \|D^j\psi_\rho\|_\infty
 \le C_j\rho^{k+1-j}\quad(1\le j\le k),
 \qquad
 \|\psi_\rho\|_{C^k}\le C_k\rho\longrightarrow0.
\end{equation}
In particular, Lemma~\ref{lem:taylor} applies, and \eqref{hr-eq-inverse-cm} proves convergence of both maps in $C^k$.

On the inner disk, the squared gradient of the logarithmic factor is
$|y-y_*|^2/(|y-y_*|^2+\rho^2)^2$. Polar integration and the uniformly bounded contribution of the cutoff annulus give
\begin{align}
 \int_P|\nabla\psi_\rho|^2\,dy
 &=2\pi\rho^{2k+2}
   \int_0^{R/2}\frac{r^3}{(r^2+\rho^2)^2}\,dr
   +O(\rho^{2k+2})\notag\\
 &=2\pi\rho^{2k+2}\log(1/\rho)
   +O(\rho^{2k+2}).\label{hr-eq-log-energy}
\end{align}

It follows from \eqref{eq:taylor-comparison} that
\begin{equation}\label{hr-eq-log-deficit}
 \Delta_\rho\asymp\rho^{2k+2}\log(1/\rho),
 \qquad
 \log\frac{\mathrm e}{\Delta_\rho}
 =(2k+2)\log(1/\rho)-\log\log(1/\rho)+O(1).
\end{equation}
Thus
$\sqrt{\Delta_\rho\log(\mathrm e/\Delta_\rho)}
\asymp\rho^{k+1}\log(1/\rho)$.
Together with \eqref{hr-eq-forward-sup}, this proves \eqref{hr-eq-endpoint}. 

\textup{(iii)} To obtain the lower bound in \eqref{hr-eq-p-growth}, take $\rho=e^{-p}$. For all sufficiently large $p$, the disk $B(y_*,\rho)$ lies where $\chi=1$, and
\[
 \psi_\rho(y)\ge
 \rho^{k+1}\bigl(p-\tfrac12\log2\bigr)
 \qquad (y\in B(y_*,\rho)).
\]
Therefore
\begin{equation}\label{hr-eq-p-core}
 \|\psi_\rho\|_{L^p(P)}
 \ge\rho^{k+1}
 \bigl(p-\tfrac12\log2\bigr)\pi^{1/p}e^{-2}
 \ge c\rho^{k+1}p.
\end{equation}
For fixed $p$ the choice $\rho=e^{-p}$ fixes the shape of the perturbation. Introduce a separate amplitude $0<\tau\le1$ and set
$h_{\rho,\tau}=\ell_B+\tau\xi\psi_\rho$,
$f_{\rho,\tau}=h_{\rho,\tau}^{-1}$.
All constants in Lemma~\ref{lem:taylor} and \eqref{eq:jac-uniform} are uniform in $\tau$. Thus \eqref{hr-eq-log-energy}, \eqref{hr-eq-forward-norm}, and \eqref{hr-eq-p-core} imply
\[
 0<\Delta_\varphi(f_{\rho,\tau})
 \le C\tau^2\rho^{2k+2}p,
 \qquad
 \|f_{\rho,\tau}-\ell_A\|_p
 \ge c\tau\rho^{k+1}p.
\]
The quotient of these estimates gives
\[
 \frac{\|f_{\rho,\tau}-\ell_A\|_p}
      {\sqrt{\Delta_\varphi(f_{\rho,\tau})}}
 \ge \frac{c\tau\rho^{k+1}p}{\sqrt C\,\tau\rho^{k+1}\sqrt p}
 \ge c_1\sqrt p .
\]
The constant $c_1$ is independent of $p$ and $\tau$. With $p$ fixed, the deficit tends to zero with $\tau$ by the preceding bound, as do both $C^k$ errors by \eqref{hr-eq-inverse-cm}. Hence \eqref{hr-eq-p-neighborhood} and \eqref{hr-eq-p-growth} hold for the same $\tau$.

\end{proof}

On the bounded domains $\Omega$ and $P$, \eqref{hr-eq-cm-convergence} implies convergence in $W^{k,q}$ for every $1\le q\le\infty$. A finite collection of Sobolev bounds is covered by choosing $k$ to be the largest prescribed order.

The same logarithmic profile gives the sharpness of the quadratic power in Corollary~\ref{cor:exp}.

\begin{proposition}\label{prop:exp-sharp}
Under the hypotheses of Theorem~\ref{hr-thm-sharpness}, the family $f_\rho$ constructed in \eqref{hr-eq-smooth-log} satisfies, for every $\nu>2$ and every $\gamma>0$,
\[
 \int_\Omega
 \exp\!\left[\gamma\left(\frac{|f_\rho(x)-Ax|}{\sqrt{\Delta_\rho}}\right)^\nu\right]\,dx
 \longrightarrow\infty \qquad(\rho\downarrow0),
\]
where $\Delta_\rho=\Delta_\varphi(f_\rho)$.
\end{proposition}

\begin{proof}
Set $D_\rho=B(y_*,\rho)$. On this disk, \eqref{hr-eq-smooth-log} gives $\psi_\rho\ge\rho^{k+1}(\log(1/\rho)-\tfrac12\log2)$. For $y\in D_\rho$ and $x=h_\rho(y)$, we have $|f_\rho(x)-Ax|=|A\xi|\psi_\rho(y)$. Hence \eqref{hr-eq-log-deficit} yields
\[
 \frac{|f_\rho(x)-Ax|}{\sqrt{\Delta_\rho}}\ge c\sqrt{\log(1/\rho)} .
\]
Since $J_{h_\rho}\ge j_0$, the set $h_\rho(D_\rho)$ has area at least $j_0\pi\rho^2$. Integrating over this set yields, for every $\nu>2$ and $\gamma>0$,
\[
 \int_\Omega \exp\!\left[\gamma\left(
 \frac{|f_\rho(x)-Ax|}{\sqrt{\Delta_\rho}}\right)^\nu\right]\,dx
 \ge c\rho^2\exp\!\left(c_\nu\gamma(\log(1/\rho))^{\nu/2}\right)
 \longrightarrow\infty .
\]

\end{proof}
\subsection{Periodic normalization and boundary lower bounds}\label{subsec:periodic-examples}

\begin{proposition}\label{prop:periodic-examples}
Assume the hypotheses of Theorem~\ref{thm:periodic}
and suppose that $\varphi$ is $C^2$ near $s$.

\begin{enumerate}
\item[(i)]
The square-root rate in the inverse $W^{1,2}$ estimate
is sharp. For the forward mapping, the square-root
rate in each fixed $L^p(Q)$ norm, $1\le p<\infty$,
and the uniform rate
$\sqrt{\Delta\log(\mathrm e/\Delta)}$
are sharp even after taking the infimum over all
translations.
Moreover, the factor $\sqrt p$ in
\eqref{eq:periodic-lp} is optimal as $p\to\infty$.

\item[(ii)]
Under the normalization $f(0)=0$, the rate
$
\sqrt{\Delta\log(\mathrm e/\Delta)}
$
for the displacement $f-\ell_A$ is sharp in
$L^p(Q)$ for every fixed $1\le p\le\infty$
and in $L^1(\partial Q)$.
\end{enumerate}

For each integer $k\ge1$, the sharpness examples
in both cases can be chosen with positive deficits
tending to zero and with
\[
f\longrightarrow\ell_A
\quad\text{in }C^k(\overline Q),
\qquad
f^{-1}\longrightarrow\ell_B
\quad\text{in }C^k(\overline P).
\]
\end{proposition}

\begin{proof}
\textup{(i)}
Take a smooth $\Lambda$-periodic profile $\psi$ and a unit vector $\xi$. Set $h=\ell_B+\xi\psi$ and $f=h^{-1}$. Lemma~\ref{lem:taylor} applies when $\|D\psi\|_\infty$ is sufficiently small. For $1\le p<\infty$ and $d\in\R^2$, the periodic change of variables \eqref{eq:cell-replace} gives
\[
 \int_Q |f(x)-Ax-d|^p\,dx
 =\int_P |A\xi\,\psi(y)+d|^p J_h(y)\,dy,\qquad j_0\le J_h\le j_1 .
\]
First, choose a smooth $\Lambda$-periodic function $\eta$
such that $\eta=0$ on $E_0$ and $\eta=1$ on $E_1$,
where $E_0$ and $E_1$ are two fixed sets of positive
measure in the torus. Set $\psi=\tau\eta$. Write $m=\min(|E_0|,|E_1|)$. Restricting the integral to these sets gives
\[
\begin{aligned}
 \int_Q |f(x)-Ax-d|^p\,dx
 &\ge j_0m\,\max\{|d|,|d+\tau A\xi|\}^p\ge j_0m\,\bigl(|\tau A\xi|/2\bigr)^p .
\end{aligned}
\]
Taking the infimum over $d$ gives $\inf_d\|f-\ell_A-d\|_p\ge c_p|\tau|$. By \eqref{eq:taylor-comparison},
\[
\Delta\asymp\tau^2,
\qquad
\|Dh-B\|_{L^2(P)}\asymp|\tau|.
\]
Since translations do not affect the gradient,
\[
\inf_{c\in\R^2}
\|h-\ell_B-c\|_{W^{1,2}(P)}
\ge \|Dh-B\|_{L^2(P)}
\ge c_0\sqrt{\Delta}.
\]

Next, periodize the logarithmic profile
\eqref{hr-eq-smooth-log} on a sufficiently small disk
whose lattice translates are disjoint and whose area
is less than $|P|/2$. Put $H_\rho=\rho^{k+1}\log(1/\rho)$. The profile vanishes on a fixed set of positive measure outside the disk and is at least $H_\rho/2$ on the core disk of area $\pi\rho^2$. If $|d|\ge|A\xi|H_\rho/4$, use the exterior set. Otherwise, use the core disk. Integrating for finite $p$, or taking the essential supremum for $p=\infty$, gives
\[
 \inf_d\|f_\rho-\ell_A-d\|_p
 \ge c H_\rho\min\{1,\rho^{2/p}\}\qquad (2\le p\le\infty)
\]
with $c$ independent of $p$. For $p=\infty$, \eqref{hr-eq-log-deficit} gives the matching uniform lower bound. For large finite $p$, take $\rho=e^{-p}$, so that $\rho^{2/p}=e^{-2}$ and $H_\rho=p\rho^{k+1}$. Multiply the profile by $0<\tau\le1$ and denote the resulting map by $f_{\rho,\tau}$. The preceding bound and \eqref{eq:taylor-comparison} give
\[
 \frac{\inf_d\|f_{\rho,\tau}-\ell_A-d\|_{L^p(Q)}}
      {\sqrt{\Delta_\varphi(f_{\rho,\tau})}}
 \ge \frac{c\tau p\rho^{k+1}}{C\tau\rho^{k+1}\sqrt p}
 \ge c'\sqrt p .
\]
With $p$ fixed, decreasing $\tau$ makes both the deficit and the $C^k$ errors as small as prescribed.

\textup{(ii)}
For the point-normalized examples, let $I=[\ell/3,2\ell/3]\times\{0\}\subset\partial Q$. The compact segment $AI$ has positive distance from $\Lambda$. Choose $0<R<1/4$ sufficiently small that
$R$ is less than one quarter of both this distance
and the shortest nonzero lattice length,
and $\pi R^2<|P|/2$.  Center the profile at the origin and denote its periodization by $\psi_\rho^{\per}$. Then $\psi_\rho^{\per}(0)=H_\rho$. Set
\begin{equation}\label{eq:pinned-family}
 h_\rho(y)=By+\xi\bigl(\psi_\rho^{\per}(y)-H_\rho\bigr),
 \qquad f_\rho=h_\rho^{-1}.
\end{equation}
Subtracting $H_\rho$ fixes the origin and preserves the derivative. Hence \eqref{eq:taylor-comparison} gives $\Delta_\rho\asymp\rho^{2k+2}\log(1/\rho)$. Outside the support disks, $h_\rho(y)=By-\xi H_\rho$. This set has measure at least $|P|/2$ in one cell. For every fixed $1\le p<\infty$, the change of variables and $|\psi_\rho^{\per}-H_\rho|\le H_\rho$ give
\[
 \frac{j_0|P|}{2}(|A\xi|H_\rho)^p
 \le \int_Q |f_\rho(x)-Ax|^p\,dx
 \le j_1|P|(|A\xi|H_\rho)^p .
\]
Taking $p$th roots gives the order $H_\rho$. The pointwise identity on the exterior set gives the same order in the uniform norm.

For $x\in I$ set $y=Ax+A\xi H_\rho$. The segment $AI$ has positive distance from the support disks. Since $H_\rho\to0$, the entire translated segment lies outside them for small $\rho$. Thus $\psi_\rho^{\per}(y)=0$, and
\[
 h_\rho(y)=B(Ax+A\xi H_\rho)-\xi H_\rho=x,\qquad
 f_\rho(x)-Ax=A\xi H_\rho \quad (x\in I).
\]
Integrating first on this fixed segment for the lower bound and using the uniform estimate on all of $\partial Q$ for the upper bound, we obtain
\[
 |I|\,|A\xi|H_\rho
 \le \int_{\partial Q}|f_\rho(x)-Ax|\,d\sigma
 \le |\partial Q|\,|A\xi|H_\rho .
\]
Now $H_\rho\asymp\sqrt{\Delta_\rho\log(\mathrm e/\Delta_\rho)}$ by \eqref{hr-eq-log-deficit}. The profiles tend to zero in $C^k$ by \eqref{hr-eq-log-derivatives}, and the derivative induction in \eqref{hr-eq-inverse-cm} applies on the periodic cells. This proves all the assertions.
\end{proof}

In particular, for $\varphi(t)=t^2$ and
$A=\operatorname{diag}(2,1)$, the family
\eqref{eq:pinned-family} belongs to the admissible
class considered in \cite{BBM} and satisfies
\[
\frac{\displaystyle
\int_{\partial Q}|f_\rho(x)-Ax|\,d\sigma}
{\sqrt{\Delta_\rho}}
\asymp
\sqrt{\log(\mathrm e/\Delta_\rho)}
\longrightarrow\infty.
\]
Thus the square-root boundary condition in
\cite{BBM} cannot be deduced from the energy
deficit and the vertex normalization alone,
even for a uniformly convex density.

\section{Sharp estimates for the forward gradient}\label{sec:gradient}

In this section, we establish sharp stability estimates for
the forward gradient under additional Sobolev regularity.
We first obtain an $L^2$ estimate and then derive the
optimal rates in higher $L^p$ norms by interpolation.

\subsection{From inverse gradients to forward gradients}

The following matrix inequality allows us to transfer
the inverse gradient estimate to the forward mapping.

\begin{lemma}\label{hr-matrix-lemma}
For every $T\in GL^+(2)$,
\begin{equation}\label{hr-matrix-bound}
 |T-I|_{\HS}^2
 \le \max\{1,\|T\|_{\op}^2\}\det T\,
       |T^{-1}-I|_{\HS}^2.
\end{equation}
\end{lemma}
\begin{proof}
Write $d=\det T$. The identities
$|T^{-1}|_{\HS}^2=|T|_{\HS}^2/d^2$ and
$\tr(T^{-1})=\tr(T)/d$ give
\[
 |T-I|_{\HS}^2-d|T^{-1}-I|_{\HS}^2
 =(d-1)\left(\frac{|T|_{\HS}^2}{d}-2\right).
\]
Since $|T|_{\HS}^2\ge2d$, the right-hand side is nonpositive when
$d\le1$. When $d\ge1$, the identity
$T-I=-T(T^{-1}-I)$ instead gives
\[
 |T-I|_{\HS}^2
 \le\|T\|_{\op}^2|T^{-1}-I|_{\HS}^2
 \le\|T\|_{\op}^2d|T^{-1}-I|_{\HS}^2.
\]
These two cases prove the assertion.
\end{proof}

\begin{theorem}\label{hr-forward-gradient-theorem}
Assume \eqref{eq:support} and \eqref{eq:quadratic}, and let
$f\in\mathcal A_A(\Omega)$. If
$\|Df\|_{L^\infty(\Omega;\op)}\le M$, then
\begin{equation}\label{hr-forward-gradient-bound}
 \|Df-A\|_{L^2(\Omega)}^2\le C_0\Delta_\varphi(f),
\end{equation}
where $C_0$ depends only on $A,a,\kappa,M$.
Consequently,
\[
 \|f-\ell_A\|_{W^{1,2}(\Omega)}
 \le C\sqrt{\Delta_\varphi(f)},
\]
where $C$ depends only on $\Omega,A,a,\kappa,M$.
\end{theorem}
\begin{proof}
Let $h=f^{-1}$. By Lemma~\ref{lem:inverse},
$h$ satisfies the Lusin $N$ property.
Since $Df\in L^\infty(\Omega)$, the mapping $f$ is locally
Lipschitz and hence satisfies the Lusin $N$ property.
Let $Z=\{x\in\Omega:J_f(x)=0\}$.
The area formula gives $|f(Z)|=0$, and the Lusin $N$
property of $h$ yields
$
|Z|=|h(f(Z))|=0.
$
Thus $Df\in GL^+(2)$ almost everywhere in $\Omega$,
and the inverse differentiation formula holds almost everywhere.

Apply Lemma~\ref{hr-matrix-lemma} with $T=BDf$. Since $Df-A=A(T-I)$, $T^{-1}-I=((Df)^{-1}-B)A$, and $\det T=J_f/\det A$, we get
\[
 |Df-A|_{\HS}^2\le C(A,M)J_f\,|(Df)^{-1}-B|_{\HS}^2 .
\]
Integrating, changing variables by $f$, and applying Corollary~\ref{cor:coercive}, we obtain
\[
 \|Df-A\|_{L^2(\Omega)}^2
 \le C(A,M)\|Dh-B\|_{L^2(P)}^2
 \le C(A,M,a,\kappa)\Delta_\varphi(f).
\]
This is \eqref{hr-forward-gradient-bound}. Since $f-\ell_A$ has zero trace, the Poincar\'e inequality gives the asserted $W^{1,2}$ bound.
\end{proof}

\subsection{Higher Sobolev bounds and sharp derivative rates}

We use the following planar Gagliardo--Nirenberg inequality \cite{Nirenberg} on a Lipschitz domain. The proof also covers $q=\infty$.

\begin{lemma}\label{lem:planar-interpolation}
Let $\Omega$ be a bounded planar Lipschitz domain. For an integer $\ell\ge1$ and $1<q\le\infty$ with $\ell>2/q$, there is a constant $C=C(\Omega,\ell,q)$ such that
\begin{equation}\label{hr-interpolation-bound}
 \|v\|_\infty
 \le C\|v\|_{W^{\ell,q}(\Omega)}^{1/(\ell+1-2/q)}
       \|v\|_2^{(\ell-2/q)/(\ell+1-2/q)}
\end{equation}
for $v\in W^{\ell,q}(\Omega)\cap L^2(\Omega)$, with the convention
$1/q=0$ when $q=\infty$.
\end{lemma}
\begin{proof}
By the universal extension theorem for Lipschitz domains
\cite{SteinSI}, there exists an
extension operator bounded simultaneously on $L^2$ and
$W^{\ell,q}$. Multiplying the extension by a smooth cutoff
equal to one near $\overline\Omega$, we obtain a compactly
supported extension $V$ satisfying 
\begin{equation}\label{hr-extension-bounds}
 \|V\|_2\le C\|v\|_2,\qquad
 \|V\|_{W^{\ell,q}(\R^2)}\le C\|v\|_{W^{\ell,q}(\Omega)}.
\end{equation}

Let $S_t$ have symbol $\chi(\xi/t)$, where $\chi$ is smooth, compactly supported and equal to one near zero. Put $d=\ell-2/q>0$. Young's inequality and dilation of the convolution kernels give
\[
 \|S_tV\|_\infty\le Ct\|V\|_2,\qquad
 \|(S_{2t}-S_t)V\|_\infty\le Ct^{-d}\|D^\ell V\|_q .
\]
Indeed, the difference symbol at unit scale can be written
as a sum of $(i\xi)^\alpha m_\alpha(\xi)$, where
$|\alpha|=\ell$ and the functions $m_\alpha$ are smooth
and compactly supported away from the origin.
Their inverse Fourier transforms are Schwartz functions.
Young's inequality therefore gives the second estimate,
including the case $q=\infty$.
Since $d>0$, the series
\[
\sum_{j=0}^{\infty}
(S_{2^{j+1}t}-S_{2^jt})V
\]
converges uniformly. Moreover, $S_{2^jt}V\to V$ in
the sense of distributions. Hence
\[
V=S_tV+\sum_{j=0}^{\infty}
(S_{2^{j+1}t}-S_{2^jt})V.
\]
Combining the preceding estimates with
\eqref{hr-extension-bounds}, we obtain
\[
\|v\|_\infty
\le C\bigl(
t\|v\|_2+
t^{-d}\|v\|_{W^{\ell,q}(\Omega)}
\bigr).
\] For $v\ne0$ the two terms balance at
\[
 t=\left(\frac{\|v\|_{W^{\ell,q}(\Omega)}}{\|v\|_2}\right)^{1/(1+d)}.
\]
Substitution gives \eqref{hr-interpolation-bound}. At $t=1$, the low-frequency estimate $\|S_1V\|_\infty\le C\|V\|_q$ gives
\begin{equation}\label{hr-sobolev-boundedness}
 \|v\|_\infty\le C\|v\|_{W^{\ell,q}(\Omega)},\qquad \ell>2/q.
\end{equation}
These bounds apply componentwise. Finally,
\begin{equation}\label{hr-finite-p-interpolation}
 \|v\|_p\le\|v\|_2^{2/p}\|v\|_\infty^{1-2/p},
 \qquad2\le p\le\infty,
\end{equation}
follows for $p<\infty$ by integrating $|v|^p\le\|v\|_\infty^{p-2}|v|^2$;
the case $p=\infty$ is immediate.
\end{proof}

\begin{theorem}\label{hr-higher-gradient-theorem}
Assume \eqref{eq:support} and \eqref{eq:quadratic}. Fix an integer
$k\ge2$, an exponent $1<q\le\infty$ and a constant $M_0>0$, with
\[
 \beta=k-\frac2q>1.
\]
There exists a constant
$C=C(\Omega,A,a,\kappa,k,q,M_0)>0$
such that, for every $f\in\mathcal A_A(\Omega)$ with
\[
\|f-\ell_A\|_{W^{k,q}(\Omega)}\le M_0,
\qquad
0<\Delta_\varphi(f)\le1,
\]
we have
\begin{equation}\label{hr-higher-gradient-rate}
\|Df-A\|_{L^p(\Omega)}
\le C\Delta_\varphi(f)^{(\beta-1+2/p)/(2\beta)},
\qquad 2\le p\le\infty.
\end{equation}
In particular,
\begin{equation}\label{hr-uniform-gradient-rate}
 \|Df-A\|_{L^\infty(\Omega)}
 \le C\Delta_\varphi(f)^{(\beta-1)/(2\beta)}.
\end{equation}
If $\varphi$ is also $C^2$ near $s$, then, for every fixed
$p\in[2,\infty]$ and every fixed $M_0>0$, the exponent in
\eqref{hr-higher-gradient-rate} is optimal.
\end{theorem}
\begin{proof}
Write $u=f-\ell_A$. Since $k-1>2/q$, applying \eqref{hr-sobolev-boundedness} to $v=Du$ with $\ell=k-1$ gives
\[
 \|Df\|_{L^\infty(\Omega;\op)}
 \le\|A\|_{\op}+CM_0.
\]
Theorem~\ref{hr-forward-gradient-theorem} then implies
\[
 \|Du\|_2\le C(\Omega,A,a,\kappa,k,q,M_0)\sqrt\Delta.
\]
Now \eqref{hr-interpolation-bound} gives
\[
 \|Du\|_\infty
 \le C\|Du\|_{W^{k-1,q}(\Omega)}^{1/\beta}
       \|Du\|_2^{(\beta-1)/\beta}
 \le C M_0^{1/\beta}\Delta^{(\beta-1)/(2\beta)}.
\]
Interpolating these bounds by \eqref{hr-finite-p-interpolation}, with $2/p=0$ at $p=\infty$, gives
\[
 \|Du\|_p
 \le \|Du\|_2^{2/p}\|Du\|_\infty^{1-2/p}
 \le C M_0^{(1-2/p)/\beta}\Delta^{(\beta-1+2/p)/(2\beta)} .
\]
Since $M_0^{(1-2/p)/\beta}\le\max\{1,M_0^{1/\beta}\}$,
the constant can be chosen uniformly for $2\le p\le\infty$.

Assume now that $\varphi$ is $C^2$ near $s$.
To prove optimality, fix $x_0\in\Omega$, a unit vector
$\xi\in\R^2$, and a nonzero real-valued
$\zeta\in C_c^\infty(B_1(0))$.  For a
sufficiently small fixed $c>0$, put
\begin{equation}\label{hr-scaling-family}
 f_r(x)=Ax+u_r(x),\qquad
 u_r(x)=c r^\beta\xi\,
        \zeta\left(\frac{x-x_0}{r}\right).
\end{equation}
For sufficiently small $r$, the perturbation is supported in $\Omega$.
For $0\le j\le k$,
\[
 \|D^ju_r\|_q
 =c r^{\beta-j+2/q}\|D^j\zeta\|_q
 =c r^{k-j}\|D^j\zeta\|_q.
\]
Thus $c$ can be chosen so that $\|u_r\|_{W^{k,q}(\Omega)}\le M_0$
for all sufficiently small $r$. Moreover,
$\|Du_r\|_\infty=O(r^{\beta-1})\to0$.
Extend $u_r$ by zero to $\R^2$. The map
$\ell_B\circ f_r=\mathrm{id}+Bu_r$ is a perturbation of the identity
with Lipschitz seminorm of the perturbation less than one.
The contraction principle gives a global bi-Lipschitz inverse.
The homotopy $\mathrm{id}+tBu_r$, $0\le t\le1$, preserves orientation,
and $f_r=\ell_A$ outside $\Omega$. Hence $f_r$ maps $\Omega$ onto
$P$, belongs to $\mathcal A_A(\Omega)$, and is a smooth diffeomorphism
with uniform bi-Lipschitz constants.

 Since $s=K(A)>1$, the function
$F\mapsto\varphi(K(F))$ is $C^2$ near $A$.  Taylor's formula,
together with $\int_\Omega Du_r\,dx=0$, gives
\[
 \Delta_\varphi(f_r)
 \le C\int_\Omega|Du_r|_{\HS}^2\,dx
 \asymp r^{2\beta}.
\]
Conversely, Theorem~\ref{hr-forward-gradient-theorem}, applied with
a uniform bound on $\|Df_r\|_\infty$, gives the reverse inequality.
Therefore,
\begin{equation}\label{hr-sharp-scaling}
 \Delta_\varphi(f_r)\asymp r^{2\beta},\qquad
 \|Df_r-A\|_p\asymp_p r^{\beta-1+2/p}.
\end{equation}
For each fixed $p$, these relations rule out every exponent larger
than $(\beta-1+2/p)/(2\beta)$ in
\eqref{hr-higher-gradient-rate}.
\end{proof}

For example, at $p=\infty$ a uniform $W^{2,\infty}$ bound gives $\beta=2$ and hence $\|Df-A\|_\infty\le C\Delta^{1/4}$. A uniform $W^{2,4}$ bound gives $\beta=3/2$ and the exponent $1/6$ in the same norm. Both exponents are sharp when $\varphi$ is $C^2$ near $s$.

\begin{corollary}\label{hr-rem-periodic-gradients}
Assume \eqref{eq:support}, \eqref{eq:quadratic},
and \eqref{eq:equivariance}.
Under the respective derivative and Sobolev bounds
of Theorems~\ref{hr-forward-gradient-theorem}
and \ref{hr-higher-gradient-theorem}, the corresponding
gradient estimates remain valid with $Q$ in place
of $\Omega$.
For the higher-order estimate, it suffices to assume
\[
\|f-\ell_A-b_0\|_{W^{k,q}(Q)}\le M_0
\]
for some constant vector $b_0$.
The resulting constant is independent of $b_0$.

If $\|Df\|_{L^\infty(Q;\op)}\le M$, then, with
$d=\fint_Q(f-\ell_A)$, we have
\[
\|f-\ell_A-d\|_{W^{1,2}(Q)}
\le C\sqrt{\Delta_\varphi(f)}.
\]
The optimality assertion in
Theorem~\ref{hr-higher-gradient-theorem}
also holds in the periodic class.
\end{corollary}
\begin{proof}
The derivative bound makes the periodic lift Lipschitz, so the
image of the source grid has measure zero. The sets $f(Q)$ and $AQ$
are therefore fundamental cells up to null sets. Since $Dh-B$ is
$\Lambda$-periodic, cutting one cell into translates of pieces of the other gives
\[
 \int_{f(Q)}|Dh-B|_{\HS}^2\,dy
 =\int_{AQ}|Dh-B|_{\HS}^2\,dy.
\]
The matrix estimate and Corollary~\ref{cor:coercive} now give the first-order bound. Taking $d=\fint_Q(f-\ell_A)$ in the periodic Poincar\'e inequality gives $\|f-\ell_A-d\|_{W^{1,2}(Q)}\le C\|Df-A\|_2$.

Under the higher-order Sobolev assumption,
\eqref{hr-sobolev-boundedness} gives a uniform bound
on $\|Df\|_{L^\infty(Q)}$.
Combining the first-order estimate with
Lemma~\ref{lem:planar-interpolation}, applied to
$Df-A$, and arguing as in
Theorem~\ref{hr-higher-gradient-theorem},
we obtain the same gradient rates.

If $\varphi$ is $C^2$ near $s$, choose $x_0\in Q$
and periodize the compactly supported perturbations
in \eqref{hr-scaling-family}.
For sufficiently small $r$, the resulting mappings
satisfy \eqref{eq:equivariance} and the prescribed
Sobolev bound. Since the integral of the gradient
of each periodic perturbation over $Q$ vanishes,
the same Taylor expansion and scaling estimates give
\[
\Delta_\varphi(f_r)\asymp r^{2\beta},
\qquad
\|Df_r-A\|_{L^p(Q)}
\asymp_p r^{\beta-1+2/p}.
\]
This proves optimality in the periodic class.
\end{proof}

\section{Strict convexity and degeneracy}\label{sec:convexity}

We now allow the supporting-line remainder to degenerate at $s$. Unless stated otherwise, we prescribe full affine boundary values and write $P=A\Omega$, $B=A^{-1}$, and $s=K(A)>1$.

\subsection{Stability moduli under strict convexity}

Balogh, B\"or\"oczky, and Mester \cite{BBM} established
stability under strict convexity, together with a distortion
bound or a quadratic growth condition at infinity.
We remove these additional assumptions and obtain a stability
modulus directly from strict convexity.

Let $\varphi$ be nondecreasing and strictly convex, and fix
$a\in\partial\varphi(s)$.
Since $s>1$, the supporting-line inequality gives
\[
a\ge\frac{\varphi(s)-\varphi(1)}{s-1}>0.
\]
Let $R_\varphi$ denote the corresponding supporting-line remainder.
For $0<r<s-1$, define
\[
c_\varphi(r)=
\inf_{\substack{t\ge1\\|t-s|\ge r}}
\frac{tR_\varphi(t)}{(t-s)^2}.
\]

\begin{lemma}\label{lem:convex}
For a strictly convex density as above, $c_\varphi(r)>0$ for each $0<r<s-1$.
\end{lemma}
\begin{proof}
Strict convexity gives $R_\varphi(t)>0$ whenever $t\ne s$.
Fix $T>s+r$. By continuity,
$tR_\varphi(t)/(t-s)^2$
has a positive minimum on
$[1,T]\cap\{|t-s|\ge r\}$.
Since $R_\varphi$ is convex and
$R_\varphi(s)=0$, for $t\ge T$ we have
\[
R_\varphi(t)
\ge\frac{R_\varphi(T)}{T-s}(t-s).
\]
Consequently,
\[
\frac{tR_\varphi(t)}{(t-s)^2}
\ge
\frac{R_\varphi(T)}{T-s}
\frac{t}{t-s}
\ge
\frac{R_\varphi(T)}{T-s}>0.
\]
Together with the minimum on the compact set, this gives the assertion.
\end{proof}

Fix $0<r_0<s-1$. Write $D=\Omega$ for full boundary data and $D=Q$ for periodic data. With the same supporting slope $a$, define
\begin{equation}\label{eq:omega}
\omega_{\varphi,D}(\delta)
=
\left[
\delta+
\inf_{0<r\le r_0}
\left\{
|D|r^2+
\frac{\delta}{c_\varphi(r)}
\right\}
\right]^{1/2}.
\end{equation}

\begin{theorem}\label{thm:degenerate}
Let $\varphi$ be nondecreasing and
strictly convex, with $\varphi(1)=1$,
and let $s>1$. Fix
$a\in\partial\varphi(s)$. Then $a>0$.
For every $1\le p<\infty$, there exist
constants $C_p>0$ and $\Delta_0>0$
such that every $f\in\mathcal A_A(\Omega)$
with $0<\Delta\le\Delta_0$ satisfies
\begin{equation*}
\|f^{-1}-\ell_B\|_{W^{1,2}(P)}
+\|f-\ell_A\|_{L^p(\Omega)}
\le C_p\,\omega_{\varphi,\Omega}(\Delta).
\end{equation*}
\end{theorem}

\begin{proposition}\label{prop:modulus}
Let $\varphi$ be nondecreasing and strictly convex,
and fix $a\in\partial\varphi(s)$, where $s=K(A)>1$.
Suppose that $f\in\mathcal A_A(\Omega)$ or that
$f$ belongs to the periodic class
\eqref{eq:equivariance}.
Let $D=\Omega$ or $Q$, respectively, set $P=AD$,
and define $u$ by \eqref{eq:periodic-normalization}.
Then
\[
\|u\|_{W^{1,2}(P)}
\le C\,\omega_{\varphi,D}(\Delta),
\]
where $C>0$ is independent of $f$ and
$\omega_{\varphi,D}$ is defined by \eqref{eq:omega}.
Moreover,
\[
\lim_{\delta\downarrow0}
\omega_{\varphi,D}(\delta)=0.
\]
\end{proposition}

\begin{proof}
Split $D$ into $\{|K_f-s|<r\}$ and its complement. By $K_f\ge1$, Lemma~\ref{lem:convex}, and \eqref{eq:deficit-split},
\[
\begin{aligned}
\int_D\frac{(K_f-s)^2}{K_f}\,dx
&\le |D|r^2
+\frac1{c_\varphi(r)}
\int_D R_\varphi(K_f)\,dx\le |D|r^2
+\frac{\Delta}{c_\varphi(r)}.
\end{aligned}
\]
Substitution in \eqref{eq:exact-energy} now gives, for $0<r\le r_0$,
\[
\begin{aligned}
\int_P|Du|_{\HS}^2\,dy
\le{}\frac{1-s^{-2}}{a}\Delta+s^{-2}\left(
|D|r^2+\frac{\Delta}{c_\varphi(r)}
\right).
\end{aligned}
\]
Taking the infimum over $r$ gives
$
\|Du\|_{L^2(P)}^2
\le C\,\omega_{\varphi,D}(\Delta)^2.
$
Since $u$ has zero trace in the
full-boundary case and zero mean in
the periodic case, the corresponding
Poincar\'e inequality yields
\[
\|u\|_{W^{1,2}(P)}
\le C\,\omega_{\varphi,D}(\Delta).
\]
Next, fix $0<r\le r_0$.
By Lemma~\ref{lem:convex},
$c_\varphi(r)>0$. Hence
\[
\limsup_{\delta\downarrow0}
\omega_{\varphi,D}(\delta)^2
\le |D|r^2.
\]
Letting $r\downarrow0$, we conclude
that
$
\omega_{\varphi,D}(\delta)
\longrightarrow0, \ 
\text{as}  \ \delta\downarrow0.
$
\end{proof}

\begin{proof}[Proof of Theorem
\ref{thm:degenerate}]
By Proposition~\ref{prop:modulus},
with $D=\Omega$,
\[
\|f^{-1}-\ell_B\|_{W^{1,2}(P)}
\le C\omega_{\varphi,\Omega}(\Delta).
\]
Since $\omega_{\varphi,\Omega}(\Delta)
\to0$ as $\Delta\downarrow0$,
we may assume that
\[
\|D(f^{-1}-\ell_B)\|_{L^2(P)}\le1.
\]
Proposition~\ref{prop:norm-transfer}
therefore gives
\[
\|f-\ell_A\|_{L^p(\Omega)}
\le C_p\omega_{\varphi,\Omega}(\Delta),
\qquad 2\le p<\infty.
\]
The remaining exponents
$1\le p<2$ follow from
H\"older's inequality.
\end{proof}

\begin{corollary}\label{cor:deg-uniform}
Under the assumptions of Theorem~\ref{thm:degenerate}, write $h=f^{-1}$ and $t=\omega_{\varphi,\Omega}(\Delta)$. For sufficiently small $\Delta>0$,
\[
 \|f-\ell_A\|_{L^\infty(\Omega)}+\|h-\ell_B\|_{L^\infty(P)}
 \le C t\sqrt{\log(\mathrm e/t^2)} .
\]
\end{corollary}
\begin{proof}
Extend $h$ by $\ell_B$ off $P$ as in the proof of Theorem~\ref{thm:full}. The extension is a plane homeomorphism and $u=h-\ell_B$ is the zero extension of the inverse perturbation. Proposition~\ref{prop:modulus} gives
\[
 \int_{B(y,2)} (|u|^2+|Du|_{\HS}^2)\le Ct^2
 \quad\text{for every } y\in\R^2 .
\]
For sufficiently small deficit, $0<t^2\le1/16$. Apply Lemma~\ref{lem:endpoint} with $E=t^2$ and use $f-\ell_A=-Au\circ f$.
\end{proof}

\subsection{Power-type degeneracy and sharp limitations}\label{subsec:degenerate-counterexample}

In this subsection, we study stability when the
supporting-line remainder has power-type degeneracy.
We establish the optimal inverse-gradient exponent
and examine the limitations of the square-root rate
for the forward mapping.

Retain the strict convexity assumptions and suppose first that for some $m>2$, $0<\rho<s-1$ and $\kappa>0$,
\begin{equation}\label{eq:mdeg}
R_\varphi(t)\ge\kappa|t-s|^m
\qquad (|t-s|\le\rho).
\end{equation}
On $r\le |t-s|\le\rho$, \eqref{eq:mdeg} gives $tR_\varphi(t)/(t-s)^2\ge\kappa r^{m-2}$. On $|t-s|\ge\rho$, the same quotient is bounded below by $c_\varphi(\rho)>0$ by Lemma~\ref{lem:convex}. Hence, for $0<r\le\rho$,
\[
 c_\varphi(r)\ge\min\{\kappa r^{m-2},c_\varphi(\rho)\}\ge c r^{m-2}.
\]
Taking $r=\Delta^{1/m}$ in \eqref{eq:omega}, we obtain
\begin{equation}\label{eq:power-modulus}
 \omega_{\varphi,D}(\Delta)^2
 \le C(\Delta+r^2+\Delta r^{2-m})\le C\Delta^{2/m}
 \qquad(0<\Delta\le\min\{1,r_0^m,\rho^m\}).
\end{equation}
In particular, Proposition~\ref{prop:modulus} gives the inverse $W^{1,2}$ bound $C\Delta^{1/m}$ in either boundary class. For full affine boundary values put $v=f-\ell_A$, $h=f^{-1}$. Since $t\sqrt{\log(\mathrm e/t^2)}$ is increasing for $0<t<1$, Corollary~\ref{cor:deg-uniform} and \eqref{eq:power-modulus} give, for sufficiently small $\Delta>0$,
\[
 \|v\|_\infty+\|h-\ell_B\|_\infty
 \le C\Delta^{1/m}\bigl(\log(\mathrm e/\Delta)\bigr)^{1/2}.
\]
Theorem~\ref{thm:full}\textup{(i)} gives
\[
\|f-\ell_A\|_{L^2(\Omega)}\le C\sqrt{\Delta},
\]
and hence the square-root rate for $1\le p\le2$.

To improve the estimate for $p>2$, we work in the
diagonal coordinates used in the proof of
Theorem~\ref{thm:full}\textup{(i)} and write
$u=h-\ell_B$. By \eqref{eq:lowp-directional},
the horizontal Poincar\'e inequality, and
\eqref{eq:power-modulus}, we have
\[
\|u\|_2+\|\partial_1u\|_2+\|\partial_2u_1\|_2
\le C\sqrt{\Delta},
\qquad
\|\partial_2u\|_2\le C\Delta^{1/m}.
\]
For $2\le p<\infty$, the planar Gagliardo--Nirenberg
inequality applied to the zero extension of $u$,
together with an area-preserving dilation, gives
\[
\|u\|_{L^p(P)}
\le C_p\|u\|_2^{2/p}
\left(
\|\partial_1u\|_2\|\partial_2u\|_2
\right)^{1/2-1/p}.
\]
Indeed, the dilation
$u(y_1,y_2)\mapsto u(\lambda y_1,\lambda^{-1}y_2)$
preserves the Lebesgue norms, while multiplying
the directional derivative norms by $\lambda$
and $\lambda^{-1}$, respectively.
Choosing $\lambda$ so that these two norms coincide
gives the asserted inequality. If either directional
derivative vanishes, then $u=0$ and the inequality
is immediate.

Consequently,
\[
\|u\|_{L^p(P)}\le C_p\Delta^{\alpha_p},
\qquad
\alpha_p=\frac{m+2}{4m}+\frac{m-2}{2mp}.
\]
To transfer this estimate to the forward mapping,
define
\[
G(z_1,z_2)=\int_0^{z_2}|A(z_1,t)|^p\,dt.
\]
Since $u\in W_0^{1,2}(P;\R^2)\cap L^\infty(P;\R^2)$,
we have $G(u)\in W_0^{1,2}(P)$.
Thus the chain rule and integration by parts give
\[
\int_P|Au|^p\partial_2u_2\,dy
=-\int_P\partial_{z_1}G(u)\partial_2u_1\,dy.
\]
Moreover,
\[
|\partial_{z_1}G(u)|\le C_p|u|^p.
\]
Proposition~\ref{prop:transfer-identity}
therefore yields
\[
\begin{aligned}
\|f-\ell_A\|_{L^p(\Omega)}^p
&\le C_p\left(
\|u\|_p^p+
\|u\|_{2p}^p
\bigl(\|\partial_1u_1\|_2+
      \|\partial_2u_1\|_2\bigr)
\right)\\
&\le C_p\left(
\Delta^{p\alpha_p}
+\Delta^{p\alpha_{2p}+1/2}
\right).
\end{aligned}
\]
Since
\[
p\alpha_{2p}+\frac12-p\alpha_p
=\frac{m+2}{4m}>0,
\]
we conclude that
\begin{equation}\label{eq:power-forward-interpolation}
\|f-\ell_A\|_{L^p(\Omega)}
\le C_p\Delta^{
\frac{m+2}{4m}+\frac{m-2}{2mp}},
\qquad 2<p<\infty.
\end{equation}

To examine sharpness, assume in addition a matching upper bound near $s$. Thus for some $\kappa_1>0$,
\begin{equation}\label{eq:two-sided-m}
\kappa|t-s|^m
\le R_\varphi(t)
\le\kappa_1|t-s|^m
\qquad (|t-s|\le\rho).
\end{equation}
For example, take
\[
 \varphi(t)=1+a(t-1)+|t-s|^m-(s-1)^m,\qquad
 a\ge m(s-1)^{m-1}.
\]
This normalized density is nondecreasing and strictly convex, with supporting-line remainder $R_\varphi(t)=|t-s|^m$.

We may assume that
$B=\operatorname{diag}(\beta_1,\beta_2)$,
where $\beta_1>\beta_2>0$.
Indeed, for a general matrix
\[
B=U\operatorname{diag}(\beta_1,\beta_2)
V^{\mathsf T},
\qquad U,V\in SO(2),
\]
a scalar perturbation $v$ supported in
$V^{\mathsf T}P$ defines
\[
h(y)=By+Ue_2v(V^{\mathsf T}y).
\]
Since rotations preserve distortion,
area, and the relevant norms,
the general case follows from the
diagonal one.

\begin{lemma}\label{lem:triangular}
Assume \eqref{eq:support} and
\eqref{eq:two-sided-m}, where $m>2$,
and let
\[
B=\operatorname{diag}(\beta_1,\beta_2),
\qquad \beta_1>\beta_2>0.
\]
Let $v\in W^{1,\infty}(\R^2)$ be
compactly supported in $P$, and set
\[
h(y)=By+(0,v(y)),\qquad f=h^{-1}.
\]
There exist constants $\eta,c,C>0$
such that, whenever
$\|Dv\|_{L^\infty(\R^2)}\le\eta$,
the mapping $h$ is an orientation-preserving
bi-Lipschitz homeomorphism of $\R^2$,
with bi-Lipschitz constants independent
of $v$, and
$f|_{\overline\Omega}\in\mathcal A_A(\Omega)$.
Moreover,
\begin{equation}\label{eq:triangular-energy}
\begin{aligned}
c\int_P\bigl(
|\partial_1v|^2+|\partial_2v|^m
\bigr)\,dy
&\le\Delta_\varphi(f)\le C\int_P\bigl(
|\partial_1v|^2+|\partial_2v|^m
\bigr)\,dy.
\end{aligned}
\end{equation}
\end{lemma}

\begin{proof}
As in the proof of Lemma~\ref{lem:taylor},
the contraction mapping argument shows
that $h$ is an orientation-preserving
bi-Lipschitz homeomorphism of $\R^2$
when $\eta$ is sufficiently small.
Since $v$ is compactly supported in $P$,
we have $h=\ell_B$ outside $P$.
Thus $h(P)=\Omega$ and
$f|_{\overline\Omega}\in\mathcal A_A(\Omega)$.
Set
\[
\lambda=
\left\|
\begin{pmatrix}
\beta_1&0\\
\partial_1v&\beta_2+\partial_2v
\end{pmatrix}
\right\|_{\op}^2.
\]
Choose $\eta$ sufficiently small that
$\beta_2+\partial_2v>0$ and
$
\beta_1^2-(\beta_2+\partial_2v)^2
\ge\delta_0>0
$
for some fixed $\delta_0$.
By Young's inequality,
\[
\begin{aligned}
&2(\partial_1v)(\beta_2+\partial_2v)
\xi_1\xi_2\le
C|\partial_1v|^2\xi_1^2
+\delta_0\xi_2^2.
\end{aligned}
\]
Hence, for every unit vector
$\xi=(\xi_1,\xi_2)$,
\[
\begin{aligned}
|Dh\,\xi|^2
={}&(\beta_1^2+|\partial_1v|^2)\xi_1^2+(\beta_2+\partial_2v)^2\xi_2^2+2(\partial_1v)(\beta_2+\partial_2v)
\xi_1\xi_2\\
\le{}&
(\beta_1^2+C|\partial_1v|^2)\xi_1^2
+\beta_1^2\xi_2^2
\le{}\beta_1^2+C|\partial_1v|^2.
\end{aligned}
\]
On the other hand, evaluating $Dh$
on the first coordinate vector gives
\[
\lambda\ge\beta_1^2+|\partial_1v|^2.
\]
Consequently,
\[
|\partial_1v|^2
\le\lambda-\beta_1^2
\le C|\partial_1v|^2.
\]
Since
\[
J_h=\beta_1(\beta_2+\partial_2v),
\qquad
s=\frac{\beta_1}{\beta_2},
\]
we have
\[
K_h-s
=
\frac{
\lambda-\beta_1^2
-(\beta_1^2/\beta_2)\partial_2v
}{
\beta_1(\beta_2+\partial_2v)
}.
\]
The preceding estimates therefore give
\[
|K_h-s|
\le C\bigl(
|\partial_2v|+|\partial_1v|^2
\bigr)
\qquad
|\partial_2v|
\le C\bigl(
|K_h-s|+|\partial_1v|^2
\bigr).
\]
Decreasing $\eta$ if necessary, we may
assume that $|K_h-s|\le\rho$,
$|\partial_1v|\le1$, and
\[
0<j_0\le J_h\le j_1<\infty,
\]
where $j_0,j_1$ are independent of $v$.
Since $m>2$, the preceding inequalities
imply
\[
|K_h-s|^m
\le C\bigl(
|\partial_2v|^m+|\partial_1v|^2
\bigr),
\qquad
|\partial_2v|^m
\le C\bigl(
|K_h-s|^m+|\partial_1v|^2
\bigr).
\]
Using \eqref{eq:two-sided-m} and
the uniform Jacobian bounds, we obtain
\[
\begin{aligned}
&(\lambda-\beta_1^2)
+R_\varphi(K_h)J_h\asymp
|\partial_1v|^2+|\partial_2v|^m.
\end{aligned}
\]

Finally, \eqref{eq:deficit-split}, the
inverse change-of-variables formula,
and $\beta_1^2|P|=s|\Omega|$ yield
\[
\Delta_\varphi(f)
=a\int_P(\lambda-\beta_1^2)\,dy
+\int_P R_\varphi(K_h)J_h\,dy.
\]
Combining this identity with the preceding pointwise
estimates proves \eqref{eq:triangular-energy}.
\end{proof}

\begin{proposition}\label{prop:lowp-counterexample}
Under the assumptions of Theorem~\ref{thm:full}\textup{(i)},
suppose that $\varphi$ is strictly convex and
$R_\varphi(t)\asymp|t-s|^m$ near $s$ for some $m>2$.
There are uniformly bi-Lipschitz mappings
$f_\varepsilon\in\mathcal A_A(\Omega)$ with
$0<\Delta_\varepsilon:=\Delta_\varphi(f_\varepsilon)\to0$
such that, for every fixed $p>2$,
\[
\frac{\|f_\varepsilon-\ell_A\|_{L^p(\Omega)}}
{\sqrt{\Delta_\varepsilon}}
\longrightarrow\infty.
\]
\end{proposition}

\begin{proof}
By the rotational reduction above,
we may assume that $B$ is diagonal.
Choose a rectangle
$
I\times(y_*-\delta,y_*+\delta)
\Subset P
$
and nonzero functions
$\chi\in C_c^\infty(I)$ and
$\psi\in C_c^\infty((-1,1))$.
To choose the width $w$, consider a perturbation of amplitude $\varepsilon w$ supported on a strip of area comparable to $w$. Its derivatives in the long and short directions have sizes $O(\varepsilon w)$ and $O(\varepsilon)$, respectively. In \eqref{eq:triangular-energy} the corresponding scales balance when
\[
 (\varepsilon w)^2 w=\varepsilon^m w
 \quad\Longleftrightarrow\quad w^2=\varepsilon^{m-2}.
\]
Accordingly, for small $\varepsilon>0$ put $w_\varepsilon=\varepsilon^{(m-2)/2}$ and set
\[
v_\varepsilon(y)
=\varepsilon w_\varepsilon
\chi(y_1)
\psi\left(\frac{y_2-y_*}{w_\varepsilon}\right),
\qquad
h_\varepsilon(y)=By+(0,v_\varepsilon(y)).
\]
Since $w_\varepsilon\to0$, the perturbation
is compactly supported in $P$ for
sufficiently small $\varepsilon$.
Moreover,
\[
\partial_1v_\varepsilon
=\varepsilon w_\varepsilon
\chi'(y_1)
\psi\left(\frac{y_2-y_*}{w_\varepsilon}\right),
\qquad 
\partial_2v_\varepsilon
=\varepsilon\chi(y_1)
\psi'\left(\frac{y_2-y_*}{w_\varepsilon}\right).
\]
Thus
\[
\|Dv_\varepsilon\|_{L^\infty(\R^2)}
\le C\varepsilon\longrightarrow0.
\]
Let $f_\varepsilon=h_\varepsilon^{-1}$.
By Lemma~\ref{lem:triangular},
$f_\varepsilon$ is admissible for
sufficiently small $\varepsilon$,
with uniform bi-Lipschitz constants.
Changing variables
$t=(y_2-y_*)/w_\varepsilon$ gives
\[
\int_P|\partial_1v_\varepsilon|^2\,dy
\asymp\varepsilon^2w_\varepsilon^3,
\qquad
\int_P|\partial_2v_\varepsilon|^m\,dy
\asymp\varepsilon^mw_\varepsilon.
\]
Since
$w_\varepsilon^2=\varepsilon^{m-2}$,
the two terms have the same order.
Consequently, Lemma~\ref{lem:triangular}
yields
\[
\Delta_\varepsilon
:=\Delta_\varphi(f_\varepsilon)
\asymp\varepsilon^2w_\varepsilon^3
\longrightarrow0.
\]
Next, the identity
\[
f_\varepsilon(x)-Ax
=-Ae_2\,v_\varepsilon(f_\varepsilon(x))
\]
and the inverse change-of-variables
formula give
\[
\begin{aligned}
\|f_\varepsilon-\ell_A\|_{L^p(\Omega)}^p
&=|Ae_2|^p
\int_P|v_\varepsilon(y)|^p
J_{h_\varepsilon}(y)\,dy\asymp_p
\varepsilon^p w_\varepsilon^{p+1},
\end{aligned}
\]
where we used the uniform positive
upper and lower bounds for
$J_{h_\varepsilon}$.
Combining the last estimate with
the deficit bound, we obtain
\[
\begin{aligned}
\frac{\|f_\varepsilon-\ell_A\|_{L^p(\Omega)}}
{\sqrt{\Delta_\varepsilon}}
&\asymp_p
\frac{\varepsilon
w_\varepsilon^{1+1/p}}
{\varepsilon w_\varepsilon^{3/2}}=w_\varepsilon^{1/p-1/2}.
\end{aligned}
\]
Since $w_\varepsilon\to0$, this ratio
tends to infinity for every fixed $p>2$.
More precisely, $w_\varepsilon=\varepsilon^{(m-2)/2}$ gives $\Delta_\varepsilon\asymp\varepsilon^{(3m-2)/2}$ and hence
\begin{equation}\label{eq:strip-deficit-power}
 \|f_\varepsilon-\ell_A\|_{L^p(\Omega)}
 \asymp_p \varepsilon^{[m+(m-2)/p]/2}
 \asymp_p \Delta_\varepsilon^{[m+(m-2)/p]/(3m-2)} .
\end{equation}
The rotational reduction above gives the same conclusion for general $A$.
\end{proof}

\begin{proposition}\label{prop:deg-inverse-sharp}
Under the assumptions of
Theorem~\ref{thm:degenerate},
suppose that \eqref{eq:two-sided-m} holds.
Then there exist uniformly bi-Lipschitz
mappings $f_\varepsilon\in\mathcal A_A(\Omega)$
such that
\[
\Delta_\varphi(f_\varepsilon)
\asymp\varepsilon^m,
\qquad
\|D(f_\varepsilon^{-1})-B\|_{L^2(P)}
\asymp\varepsilon.
\]
In particular, the exponent $1/m$
in the inverse-gradient estimate is optimal.
\end{proposition}

\begin{proof}
Use the diagonal coordinates of Lemma~\ref{lem:triangular}.

Choose a rectangle $I\times J\Subset P$
and nonnegative functions
$\chi\in C_c^\infty(I)$ and
$\psi\in C_c^\infty(J)$, each equal
to $1$ on a subinterval of positive length.
For sufficiently small $\varepsilon>0$,
set
$
n_\varepsilon
=\left\lceil
\varepsilon^{-(m-2)/2}
\right\rceil,
$
and define
\[
v_\varepsilon(y)
=\frac{\varepsilon}{n_\varepsilon}
\chi(y_1)\psi(y_2)
\sin(n_\varepsilon y_2),
\qquad
h_\varepsilon(y)
=By+(0,v_\varepsilon(y)).
\]
Let $f_\varepsilon=h_\varepsilon^{-1}$.

Differentiation gives
\[
\|\partial_1v_\varepsilon\|_{L^\infty}
\le C\frac{\varepsilon}{n_\varepsilon},
\qquad
\partial_2v_\varepsilon
=\varepsilon\chi(y_1)\psi(y_2)
\cos(n_\varepsilon y_2)
+O\left(\frac{\varepsilon}{n_\varepsilon}\right),
\]
where the remainder is uniform in $y$.
Thus $\|Dv_\varepsilon\|_{L^\infty}
\le C\varepsilon\to0$.

By Lemma~\ref{lem:triangular},
$f_\varepsilon$ is admissible for
sufficiently small $\varepsilon$,
with uniform bi-Lipschitz constants.
Moreover,
\[
\int_P|\partial_1v_\varepsilon|^2\,dy
\le C\frac{\varepsilon^2}{n_\varepsilon^2}
\le C\varepsilon^m,
\qquad
\int_P|\partial_2v_\varepsilon|^m\,dy
\le C\varepsilon^m.
\]
Choose a fixed subrectangle
$I_0\times J_0\Subset I\times J$
on which $\chi=\psi=1$.
There,
$
\partial_2v_\varepsilon(y)
=\varepsilon\cos(n_\varepsilon y_2).
$
Since $n_\varepsilon\to\infty$
and $J_0$ has positive length,
\[
\int_{J_0}
|\cos(n_\varepsilon y_2)|^q\,dy_2
\ge c_q>0,
\qquad q\in\{2,m\},
\]
for all sufficiently small $\varepsilon$.
Consequently,
\[
\int_P|\partial_2v_\varepsilon|^m\,dy
\ge c\varepsilon^m,\qquad
c\varepsilon^2
\le\int_P|Dv_\varepsilon|^2\,dy
\le C\varepsilon^2.
\]
Applying Lemma~\ref{lem:triangular},
we obtain
$
\Delta_\varphi(f_\varepsilon)
\asymp\varepsilon^m.
$
Since
\[
D(f_\varepsilon^{-1})-B
=e_2\otimes Dv_\varepsilon,
\]
we also have
\[
\|D(f_\varepsilon^{-1})-B\|_{L^2(P)}
=\|Dv_\varepsilon\|_{L^2(P)}
\asymp\varepsilon.
\]

\end{proof}

For $2<p<\infty$, the exponent in
\eqref{eq:power-forward-interpolation} is
\[
\alpha=\frac{m+2}{4m}+\frac{m-2}{2mp}.
\]
Under the two-sided condition \eqref{eq:two-sided-m},
the strip construction \eqref{eq:strip-deficit-power}
rules out every exponent larger than
\[
\sigma=\frac{m+(m-2)/p}{3m-2}.
\]
The difference is
\[
\sigma-\alpha
=\frac{(m-2)^2(p-2)}{4mp(3m-2)}>0.
\]
Thus the present upper and lower estimates do not
determine the optimal forward displacement exponent
for $2<p<\infty$. In contrast, the inverse-gradient
exponent $1/m$ is optimal.

\section{Spiral stretches on annuli}\label{sec:annuli}

In this section, we extend the preceding stability results
to spiral stretches on annuli by means of logarithmic
coordinates. We first establish stability in a fixed relative
homotopy class and then study stability with respect to
global minimizers.
For related extremal problems on annuli, see
\cite{AIM,FZ,FTWS2016,IKO,MMJ2012,IOHopf}.

\subsection{Stability in a fixed relative homotopy class}
Let $g$ satisfy the boundary conditions \eqref{eq:ann-boundary}
and belong to the relative homotopy class determined by
$N\in\mathbb Z$. Put $\Theta=\theta+2\pi N$.
The corresponding spiral stretch $S_N$ has constant distortion
\begin{equation}\label{eq:ann-distortion}
s_N=
\frac{
k^2+1+(\Theta/L)^2+
\sqrt{
\bigl(k^2+1+(\Theta/L)^2\bigr)^2-4k^2
}
}{2k}.
\end{equation}
Since $\mu(\mathbb A_q)=2\pi L$, H\"older's inequality extends the finite-$L^p$ estimate of Theorem~\ref{thm:annulus} to $1\le p<2$. We also obtain the following exponential estimate.

\begin{corollary}\label{cor:annulus-exp}
Under the assumptions of Theorem~\ref{thm:annulus},
write $\Delta=\Delta_N(g)$.
There exist $\gamma,C>0$, depending only on
$q,k,\theta,N,a,\kappa$, such that for
$0<\Delta\le\Delta_0$,
\begin{equation*}
\int_{\mathbb A_q}
\exp\left(\gamma\frac{|g-S_N|^2}{\Delta}\right)\,d\mu
\le C.
\end{equation*}
\end{corollary}
Under the local $C^2$ assumption in Theorem~\ref{thm:annulus},
the factor $\sqrt p$ is optimal for large $p$,
and the quadratic power in Corollary~\ref{cor:annulus-exp}  is critical.  For each prescribed integer $j\ge1$, the smooth examples have $\Delta_N(g_\nu)\to0$ and
\begin{equation}
\label{hr-ann-smooth-convergence}
 g_\nu\longrightarrow S_N
 \quad\text{in }C^j(\overline{\mathbb A_q}),
 \qquad
 g_\nu^{-1}\longrightarrow S_N^{-1}
 \quad\text{in }C^j(\overline{\mathbb A_{q^k}}).
\end{equation}

\subsection{Logarithmic reduction and proof}\label{subsec:ann-logarithmic}

\begin{lemma}\label{lem:ann-lift}
Let $g:\overline{\mathbb A_q}\to
\overline{\mathbb A_{q^k}}$
be an orientation-preserving homeomorphism of finite
distortion in $W^{1,1}(\mathbb A_q)$ satisfying
\eqref{eq:ann-boundary}. Then the following assertions hold.

\begin{enumerate}
\item[(i)]
The mapping $g$ admits a unique continuous lift
$
F:[-L,0]\times\R\rightarrow[-kL,0]\times\R
$
satisfying
\[
g(e^{x+it})=e^{F_1(x,t)+iF_2(x,t)},
\qquad F(0,t)=(0,t).
\]
Moreover,
\[
F(-L,t)=(-kL,t+\Theta),\qquad
F(x,t+2\pi)=F(x,t)+(0,2\pi),
\]
where $\Theta=\theta+2\pi N$ for a unique integer
$N\in\Z$ determining the relative homotopy class of $g$.

\item[(ii)]
Set
\[
A=
\begin{pmatrix}
k&0\\
-\Theta/L&1
\end{pmatrix},
\qquad B=A^{-1},
\]
and
\[
Q=(-L,0)\times(0,2\pi),\qquad
\Lambda_0=\Z(L,0)+\Z(0,2\pi),\qquad
\Lambda=A\Lambda_0.
\]
Then $F|_{\overline Q}$ extends uniquely to an
orientation-preserving homeomorphism of finite distortion
in $W_{\mathrm{loc}}^{1,1}(\R^2;\R^2)$ satisfying
\[
F(z+\lambda)=F(z)+A\lambda,
\qquad \lambda\in\Lambda_0.
\]

\item[(iii)]
Let $H=F^{-1}$, $u=H-\ell_B$, and
$
P=(-kL,0)\times(0,2\pi).
$
Then $u$ is $\Lambda$-periodic and satisfies
\[
u(0,t)=u(-kL,t)=0
\qquad(t\in\R).
\]
Moreover, both $P$ and $AQ$ are fundamental cells
of $\Lambda$, and every locally integrable
$\Lambda$-periodic function has the same integral
over these two cells.
\end{enumerate}
\end{lemma}

\begin{proof}
Since the closed strip
$[-L,0]\times\R$ is simply connected,
the map $g\circ\exp$ admits a continuous
logarithmic lift. The outer boundary
condition determines this lift uniquely
by requiring $F(0,t)=(0,t)$.
The difference
\[
F(x,t+2\pi)-F(x,t)
\]
is continuous and takes values in
$\{(0,2\pi j):j\in\Z\}$.
It is therefore constant. Evaluating
at $x=0$ gives
\[
F(x,t+2\pi)=F(x,t)+(0,2\pi).
\]
Similarly, the inner boundary condition
implies
\[
F(-L,t)=(-kL,t+\theta+2\pi N)
\]
for a unique integer $N$.
Applying the same lifting argument to $g^{-1}$
gives a continuous lift normalized on the outer
boundary line. By uniqueness of the normalized
lifts, its compositions with $F$ are the identity
mappings on the corresponding strips.
Thus $F$ is a homeomorphism between the two closed strips.

We next verify the homotopy statement.
By the homotopy lifting property,
$N$ remains unchanged under homotopies
that fix the boundary pointwise.
Conversely, for a lift with integer $N$,
consider
\[
F_\tau=(1-\tau)F+\tau\ell_A,
\qquad 0\le\tau\le1.
\]
Both $F$ and $\ell_A$ take values in
$[-kL,0]\times\R$, satisfy the same
angular equivariance relation, and
agree on the two boundary lines.
Consequently, exponentiation of
$F_\tau$ gives a homotopy relative
to the boundary between $g$ and
the spiral stretch with total twist
$\Theta$. Hence $N$ determines the
relative homotopy class.
To extend $F$ to the plane, observe
that
\[
F(0,t)-F(-L,t)
=(kL,-\Theta)=A(L,0).
\]
For $-L\le x\le0$ and $n\in\Z$,
define
\[
\widetilde F(x+nL,t)
=F(x,t)+n(kL,-\Theta).
\]
The boundary identity makes this
definition consistent on adjacent
strips. Since $F$ maps
$[-L,0]\times\R$ homeomorphically
onto $[-kL,0]\times\R$, the translated
strips are mapped homeomorphically
onto the corresponding translated
target strips. Thus $\widetilde F$
is a homeomorphism of $\R^2$.
Together with the angular equivariance
relation, the extension satisfies
\[
\widetilde F(z+\lambda)
=\widetilde F(z)+A\lambda,
\qquad \lambda\in\Lambda_0.
\]
This relation also proves uniqueness.
We henceforth write $F$ for the
extended mapping.

The local logarithmic and exponential
coordinates have bounded derivatives
on the annuli under consideration.
The Sobolev chain rule therefore gives
$F\in W^{1,1}(Q)$, and conformal
invariance preserves finite distortion.
The trace-matching argument of
Lemma~\ref{lem:extension} then gives
the same properties locally for the
extension.
Taking inverses in the equivariance
relation yields
\[
H(y+\mu)=H(y)+B\mu,
\qquad\mu\in\Lambda.
\]
Consequently, $u=H-\ell_B$ is
$\Lambda$-periodic.
The boundary values of $F$ give
\[
H(0,t)=(0,t),\qquad
H(-kL,t)=(-L,t-\Theta).
\]
Since $\ell_B$ has the same values,
$
u(0,t)=u(-kL,t)=0.
$

Finally, since
$\Lambda=\mathbb Z(kL,-\Theta)
+\mathbb Z(0,2\pi)$, both
$P$ and $AQ$ are fundamental cells.
Equality of their periodic integrals
follows as in \eqref{eq:cell-replace}.

\end{proof}

Exponentiating $\ell_A$ gives $S_N$. Since $\det A=k$ and $\tr(A^{\mathsf T}A)=k^2+1+(\Theta/L)^2$, the larger eigenvalue of $A^{\mathsf T}A$ divided by $k$ equals $s_N$ in \eqref{eq:ann-distortion}. Hence $K(A)=s_N$. Conformal invariance of distortion and $d\mu(e^{x+it})=dx\,dt$ give
\begin{equation}\label{eq:ann-energy}
\begin{aligned}
&\int_{\mathbb A_q}\varphi(K_g)\,d\mu
=\int_Q\varphi(K_F)\,dx\,dt,\\
&\Delta_N(g)
=\int_{\mathbb A_q}\varphi(K_g)\,d\mu-2\pi L\varphi(s_N)=\Delta_\varphi(F).
\end{aligned}
\end{equation}

\begin{lemma}\label{lem:ann-coordinates}
Let $F$ and $H$ be as in Lemma~\ref{lem:ann-lift},
and assume that $K_F\in L^1(Q)$.
Put $E(x,t)=e^{x+it}$.
For $(T,M)=(F,A)$ or $(H,B)$, set
\[
w=T-\ell_M,\qquad
W=E\circ T-E\circ\ell_M.
\]
Then $|W|\le |w|$ on the corresponding strip, and
\begin{equation}\label{eq:ann-coordinates}
DW=DE(T)Dw+\bigl(DE(T)-DE(Mz)\bigr)M
\quad\text{a.e.}
\end{equation}
In particular, $|DW|\le C(|Dw|+|w|)$. At points where $|w|\le1$ we also have $|W|\asymp |w|$ and $|Dw|\le C(|DW|+|W|)$. Passing between a function on the annulus and its pullback preserves comparability of their $L^p$ norms and of their gradient norms, with constants uniform for $1\le p\le\infty$.
\end{lemma}
\begin{proof}
By Lemma~\ref{lem:inverse} and periodicity,
$H\in W_{\mathrm{loc}}^{1,2}(\R^2;\R^2)$.
The first coordinate ranges over a fixed interval of $(-\infty,0]$, on which $\|DE\|_{\op}\le1$, and both $D^2E$ and $(DE)^{-1}$ are bounded. The mean value theorem gives $|W|\le|w|$, and the chain rule gives the identity \eqref{eq:ann-coordinates}. For $|w|\le1$, write $\zeta=w_1+iw_2$. Then
\[
 |W|=|E(Mz)|\,|e^\zeta-1|\asymp|\zeta|=|w|.
\]
Here $|E(Mz)|$ is bounded away from zero and $|e^\zeta-1|\asymp|\zeta|$ on the closed unit disk. Solving the derivative identity for $Dw$ now gives
\[
\begin{aligned}
 Dw &=(DE(T))^{-1}\bigl[DW-(DE(T)-DE(Mz))M\bigr],\\
 |Dw|&\le C(|DW|+|w|)\le C(|DW|+|W|).
\end{aligned}
\]
Finally, on a fundamental rectangle $E^*d\mu=dx\,dt$ and $E^*d\mathcal L^2=e^{2x}\,dx\,dt$. Both $e^{2x}$ and the singular values of $DE$ have positive lower and finite upper bounds there, giving the stated norm comparisons.
\end{proof}
\begin{proof}[Upper bounds in Theorem~\ref{thm:annulus} and Corollary~\ref{cor:annulus-exp}]
By Lemma~\ref{lem:ann-lift}, the lift $F$ satisfies
the periodic equivariance condition.
Translating the source rectangle and making the corresponding
translation in the target, we rescale both planes by
$1/(2\pi)$. The resulting fundamental rectangle has
width $L/(2\pi)$ and height $1$.

The affine matrix and the distortion are unchanged,
while the energy deficit is multiplied by $(2\pi)^{-2}$.
Consequently, Theorem~\ref{thm:periodic} applies
to the rescaled mapping.
Returning to the original coordinates and using
\eqref{eq:ann-energy}, we obtain $\Delta_N(g)\ge0$,
with constants depending only on the fixed annular data.

If $\Delta=0$, then
$F=\ell_A+b$ for some constant vector
$b$. Since $F(0,t)=(0,t)$, we have
$b=0$, and hence $g=S_N$.
Conversely, $S_N$ has zero deficit.
Let $H=F^{-1}$ and $u=H-\ell_B$.
By Theorem~\ref{thm:periodic} and
the fundamental-cell identity,
\[
\int_P|Du|_{\HS}^2\,dy
=\int_{AQ}|Du|_{\HS}^2\,dy
\le C\Delta.
\]
Moreover, Lemma~\ref{lem:ann-lift}
gives
\[
u(0,t)=u(-kL,t)=0.
\]
Applying the one-dimensional
Poincar\'e inequality on almost every
horizontal slice, we obtain
\begin{equation}\label{eq:ann-poincare}
\|u\|_{L^2(P)}
\le kL\|\partial_1u\|_{L^2(P)}
\le C\sqrt{\Delta}.
\end{equation}
Thus the radial traces control the translation as well as the inverse perturbation. Indeed, set $c=\fint_Pu=\fint_{AQ}u$ and $b=-Ac$. By \eqref{eq:ann-poincare},
\[
 |b|\le\|A\|_{\op}|P|^{-1/2}\|u\|_{L^2(P)},\qquad
 \|u\|_{W^{1,2}(P)}+|b|\le C\sqrt{\Delta}.
\]
Since $|b|\le C\sqrt{\Delta}$, Theorem~\ref{thm:periodic} gives the asserted finite-$L^p$ and uniform bounds after restoring the translations $b$ and $Bb$. The exponential estimate of Corollary~\ref{cor:exp} also holds for $F-\ell_A$, since $|F-\ell_A|^2\le2|F-\ell_A-b|^2+2|b|^2$.

Lemma~\ref{lem:ann-coordinates} transfers the forward
estimates to $g-S_N$ and the uniform inverse estimate
to $g^{-1}-S_N^{-1}$.
Moreover, by conformal invariance of the planar
Dirichlet integral,
\[
\begin{aligned}
&\int_{\mathbb A_{q^k}}
|D(g^{-1}-S_N^{-1})|_{\HS}^2\,d\mathcal L^2=
\int_P|D(E\circ H-E\circ\ell_B)|_{\HS}^2\,dy
\le C\|u\|_{W^{1,2}(P)}^2.
\end{aligned}
\]
The corresponding $L^2$ estimate follows from
$|E\circ H-E\circ\ell_B|\le |u|$.
Thus
\[
\|g^{-1}-S_N^{-1}\|_{W^{1,2}(\mathbb A_{q^k})}
\le C\sqrt{\Delta}.
\]
\end{proof}

Since $1\le |z|^{-2}\le q^{-2}$
on $\mathbb A_q$, the forward estimates
have the same rates with respect to
ordinary planar Lebesgue measure.

\begin{proof}[Sharpness in Theorem~\ref{thm:annulus}]
Assume that $\varphi$ is $C^2$ near $s_N$.  Take either profile from the proof of Theorem~\ref{hr-thm-sharpness} on a disk compactly contained in $P$ with disjoint lattice translates. Write $\psi$ for its periodization and set $H(y)=By+e_2\psi(y)$ and $F=H^{-1}$, where $e_2=(0,1)^{\mathsf T}$. By Lemma~\ref{lem:taylor}, the mappings $H$ and $F$
are uniformly bi-Lipschitz for sufficiently small
perturbations, and
\[
\Delta_\varphi(F)
\asymp\int_P|\nabla\psi|^2\,dy.
\]
The perturbation is angular, is periodic, and vanishes near both radial boundary lines. Thus $F$ descends to an annular map $g$ with the prescribed boundary values and the same relative homotopy integer $N$.

The energy identity \eqref{eq:ann-energy} preserves the deficit. Since $Ae_2=e_2$, substituting $y=F(x)$ into $H(y)=By+e_2\psi(y)$ gives
\[
 H(y)-By=e_2\psi(y),\qquad F(x)-Ax=-e_2\psi(F(x)).
\]
For these small perturbations Lemma~\ref{lem:ann-coordinates} gives a two-sided pointwise comparison. Thus, for finite $p$, changing variables by $E$ gives
\[
\begin{aligned}
 \|g-S_N\|_{L^p(\mathbb A_q,d\mu)}
 &=\|E\circ F-E\circ\ell_A\|_{L^p(Q)}\asymp\|F-\ell_A\|_{L^p(Q)} .
\end{aligned}
\]
The comparison constants are independent of $p$, and the pointwise bound also applies to suprema. Thus the finite-$L^p$, uniform, and large-$p$
lower bounds transfer to the annulus.

For the logarithmic profile, the periodic
change-of-variables formula and the uniform lower
bound for $J_H$ give, for every $\nu>2$ and $\gamma>0$,
\[
\begin{aligned}
&\int_{\mathbb A_q}
\exp\left[
\gamma\left(
\frac{|g_\rho-S_N|}{\sqrt{\Delta_N(g_\rho)}}
\right)^\nu
\right]\,d\mu\ge
c\rho^2\exp\left[
c_\nu\gamma
(\log(1/\rho))^{\nu/2}
\right]\longrightarrow\infty.
\end{aligned}
\]
This proves the optimality of the power $2$
in Corollary~\ref{cor:annulus-exp}.

For a fixed profile of amplitude $\tau$, the same pointwise comparison gives an inverse $L^2$ error of order $|\tau|$, while $\Delta_N(g)\asymp\tau^2$. Write $V=g^{-1}-S_N^{-1}$. Its zero boundary trace gives
\[
 \sqrt{\Delta_N(g)}\asymp|\tau|
 \le C\|V\|_{L^2(\mathbb A_{q^k})}
 \le C'\|DV\|_{L^2(\mathbb A_{q^k})}.
\]
This proves the inverse gradient lower bound. For each prescribed $j$, the chain rule in fixed logarithmic and exponential charts carries the $C^j$ convergence in \eqref{hr-eq-cm-convergence} to \eqref{hr-ann-smooth-convergence}.
\end{proof}

\subsection{Stability relative to global minimizers}\label{subsec:ann-class-comparison}

Let $s_N$ be the value in \eqref{eq:ann-distortion} for $\Theta=\theta+2\pi N$. For $\theta\in[-\pi,\pi]$, write
\[
\mathcal N_\theta=
\begin{cases}
\{0\},&|\theta|<\pi,\\
\{0,-1\},&\theta=\pi,\\
\{0,1\},&\theta=-\pi.
\end{cases}
\]

\begin{proposition}\label{prop:ann-global}
Let $\varphi$ be nondecreasing and convex.
Let $g:\overline{\mathbb A_q}\to\overline{\mathbb A_{q^k}}$
be a homeomorphism that preserves orientation in $\mathbb A_q$,
belongs to $W^{1,1}(\mathbb A_q;\R^2)$, has finite distortion,
satisfies \eqref{eq:ann-boundary}, and obeys
$\int_{\mathbb A_q}\varphi(K_g)\,d\mu<\infty$.
Assume that $s_0>1$ and fix $a\in\partial\varphi(s_0)$
with $a>0$. Set

\[
\delta(g)
=\int_{\mathbb A_q}\varphi(K_g)\,d\mu
-2\pi L\varphi(s_0),
\qquad
s_*=\min_{N\notin\mathcal N_\theta}s_N.
\]
Then the following assertions hold.

\begin{enumerate}
\item[(i)]
The global minimum for the boundary values
\eqref{eq:ann-boundary} is $2\pi L\varphi(s_0)$.
Moreover,
\[
\delta_*
:=2\pi L\bigl(\varphi(s_*)-\varphi(s_0)\bigr)>0.
\]
If $\delta(g)<\delta_*$, then the relative homotopy
integer $N$ of $g$ belongs to $\mathcal N_\theta$
and $\Delta_N(g)=\delta(g)$.

\item[(ii)]
If
\[
R_\varphi(t)
:=\varphi(t)-\varphi(s_0)-a(t-s_0)>0
\]
for every $t\ge1$ with $t\ne s_0$, then the global
minimizers are precisely
$\{S_N:N\in\mathcal N_\theta\}$.
In particular, this holds if $\varphi$ is strictly convex.

\item[(iii)]
If \eqref{eq:quadratic} holds at $s=s_0$ for the
supporting slope $a$, then, for sufficiently small
positive $\delta(g)$, the estimates in
Theorem~\ref{thm:annulus} hold with
$\Delta=\delta(g)$, uniformly over the minimizing
classes. In particular,
\[
\begin{aligned}
&\min_{N\in\mathcal N_\theta}
\left(
\|g-S_N\|_{L^\infty(\mathbb A_q)}
+\|g^{-1}-S_N^{-1}\|_{L^\infty(\mathbb A_{q^k})}
\right)\le
C\sqrt{\delta(g)\log\frac{\mathrm e}{\delta(g)}}.
\end{aligned}
\]
\end{enumerate}
\end{proposition}

\begin{proof}
\textup{(i)}
Let $g$ be a finite-energy mapping in class $N$,
and let $F$ be its logarithmic lift.
The supporting-line inequality at $s_0$ and $a>0$
imply that $K_F\in L^1(Q)$.
Hence Proposition~\ref{prop:energy} gives
\[
\int_QK_F\,dx\ge |Q|s_N.
\]
Consequently, Jensen's inequality
and the monotonicity of $\varphi$
yield
\[
\begin{aligned}
\int_{\mathbb A_q}
\varphi(K_g)\,d\mu
&=\int_Q\varphi(K_F)\,dx\ge |Q|\varphi\left(
\frac1{|Q|}\int_QK_F\,dx
\right)\ge 2\pi L\varphi(s_N).
\end{aligned}
\]
Equality is attained by the spiral
stretch $S_N$.

Formula \eqref{eq:ann-distortion} shows that $s_N$ increases strictly with $|\theta+2\pi N|$. Its minimum is therefore attained precisely on $\mathcal N_\theta$, with $s_*>s_0$. The supporting line at $s_0$ gives $\delta_*\ge2\pi La(s_*-s_0)>0$. Each other class has deficit at least $\delta_*$.
In the minimizing classes, $\delta(g)=\Delta_N(g)$.

\textup{(ii)}
Assume that $R_\varphi(t)>0$ for $t\ne s_0$.
If $\delta(g)=0$, the deficit decomposition
\eqref{eq:deficit-split} gives
\[
R_\varphi(K_F)=0
\qquad\text{a.e. in }Q.
\]
Hence $K_F=s_0$ almost everywhere.
By \eqref{eq:exact-energy} and the fundamental-cell
identity in Lemma~\ref{lem:ann-lift}\textup{(iii)},
\[
\int_P |DH-B|_{\mathrm{HS}}^2\,dy=0.
\]
The radial boundary conditions imply $H=\ell_B$,
and consequently $g=S_N$.

\textup{(iii)}
Under \eqref{eq:quadratic}, the quantitative
estimates follow from Theorem~\ref{thm:annulus}.
The thresholds and constants can be chosen uniformly
over the finite set $\mathcal N_\theta$.

\end{proof}
\begin{remark}

At a half turn there are two minimizing stretches. For $\theta=\pi$ they are
\[
 S_0(z)=z|z|^{k-1}e^{-i\pi\log|z|/L},\qquad
 S_{-1}(z)=z|z|^{k-1}e^{i\pi\log|z|/L}.
\]
They have the same boundary values and energy. On $|z|=\sqrt q$ their angular factors are $i$ and $-i$, respectively, so $|S_0(z)-S_{-1}(z)|=2q^{k/2}$. Thus even at zero global deficit the uniform distance to a preassigned member of the pair can be positive.
\end{remark}

\subsection{Strict convexity and derivative estimates}\label{subsec:ann-further}

For strictly convex densities, Proposition~\ref{prop:modulus}
replaces the square-root inverse-gradient bound by a stability modulus.
The same logarithmic lifting argument then gives the following result.

\begin{corollary}\label{cor:ann-modulus}
Let $\varphi$ be nondecreasing and strictly convex.
Fix a relative homotopy class with $s=s_N>1$
and choose $a\in\partial\varphi(s)$.
Write
\[
\Delta=\Delta_N(g),\qquad
t=\omega_{\varphi,Q}(\Delta),
\]
where $\omega_{\varphi,Q}$ is defined by
\eqref{eq:omega}.
There exist constants $\Delta_0,C>0$ and, for each
$1\le p<\infty$, a constant $C_p>0$ such that
for $0<\Delta\le\Delta_0$,
\begin{align*}
&\|H-\ell_B\|_{W^{1,2}(P)}
+\|g^{-1}-S_N^{-1}\|_{W^{1,2}(\mathbb A_{q^k})}
\le Ct,\\
&\|g-S_N\|_{L^p(\mathbb A_q,d\mu)}
\le C_p t,\\
&\|g-S_N\|_{L^\infty(\mathbb A_q)}
+\|g^{-1}-S_N^{-1}\|_{L^\infty(\mathbb A_{q^k})}
\le Ct\sqrt{\log(\mathrm e/t^2)}.
\end{align*}
Under \eqref{eq:mdeg}, the first two estimates
are of order $O(\Delta^{1/m})$, and the uniform
estimate is of order
\[
O\left(\Delta^{1/m}
\sqrt{\log(\mathrm e/\Delta)}\right).
\]
\end{corollary}

\begin{proof}
After the fixed rectangle normalization used in
the proof of Theorem~\ref{thm:annulus},
Proposition~\ref{prop:modulus} and
\eqref{eq:ann-energy} give
\[
\|DH-B\|_{L^2(P)}\le Ct.
\]
The radial zero traces and the one-dimensional
Poincar\'e inequality used in
\eqref{eq:ann-poincare} give
\[
 \|H-\ell_B\|_{W^{1,2}(P)}\le Ct,\qquad
 \bigl|A\fint_P(H-\ell_B)\bigr|\le Ct.
\]
For small $\Delta$, Proposition~\ref{prop:norm-transfer} bounds the centered forward displacement by $C_pt$ in $L^p(Q)$ for $2\le p<\infty$. The second estimate absorbs the translation, and H\"older's inequality gives the remaining finite exponents. The value and derivative comparisons in Lemma~\ref{lem:ann-coordinates} transfer both bounds to the annuli. Since $u=H-\ell_B$ is $\Lambda$-periodic and
\[
\|u\|_{W^{1,2}(P)}\le Ct,
\]
periodicity gives
\[
\int_{B(y,2)}
\bigl(|u|^2+|Du|_{\mathrm{HS}}^2\bigr)
\le Ct^2
\qquad (y\in\mathbb R^2).
\]
For sufficiently small $\Delta$, we have
$0<t^2\le 1/16$. Applying Lemma~\ref{lem:endpoint} with
$E=t^2$ yields
\[
\|u\|_{L^\infty(\mathbb R^2)}
\le Ct\sqrt{\log(e/t^2)}.
\]
The identity $F-\ell_A=-Au\circ F$ and
Lemma~\ref{lem:ann-coordinates}  give the uniform estimate on the annuli.

Finally, under \eqref{eq:mdeg},
\eqref{eq:power-modulus} gives
$t\le C\Delta^{1/m}$.
Since $t\sqrt{\log(\mathrm e/t^2)}$ is increasing
on $(0,1)$, the asserted estimates follow.
\end{proof}

\begin{corollary}\label{hr-ann-corollary}
Assume the hypotheses of Theorem~\ref{thm:annulus},
and let $F$ be the normalized lift given by
Lemma~\ref{lem:ann-lift}.
Fix an integer $m\ge2$, $1<r\le\infty$, and $M>0$.
Suppose that
\begin{equation}\label{hr-ann-lift-bound}
\beta=m-\frac2r>1,
\qquad
\|F-\ell_A\|_{W^{m,r}(Q)}\le M.
\end{equation}
Then there exist constants $C,\Delta_0>0$, depending
only on $q,k,\theta,N,a,\kappa,m,r,M$, such that
for $0<\Delta=\Delta_N(g)\le\Delta_0$,
\begin{equation}\label{hr-ann-gradient-rate}
\|Dg-DS_N\|_{L^p(\mathbb A_q)}
\le C\Delta^{\frac{\beta-1+2/p}{2\beta}},
\qquad 2\le p\le\infty.
\end{equation}
The norm is taken with respect to planar Lebesgue
measure, with the convention $1/\infty=0$.

If $\varphi$ is $C^2$ near $s_N$, the exponent in
\eqref{hr-ann-gradient-rate} is sharp for each fixed $p$.
Moreover, there exists a sequence of smooth
mappings $g_\nu$ realizing this sharpness such that
their normalized lifts satisfy
\eqref{hr-ann-lift-bound} and
\[
\sup_\nu
\|g_\nu-S_N\|_{W^{m,r}(\mathbb A_q)}<\infty.
\]
\end{corollary}

\begin{proof}
Write $E(x,t)=e^{x+it}$ and $v=F-\ell_A$. The perturbation $v$ has zero radial traces:
\begin{equation}
\label{hr-ann-radial-traces}
 v(-L,t)=v(0,t)=0.
\end{equation}
After the fixed rectangle normalization used in the proof of Theorem~\ref{thm:annulus}, condition \eqref{hr-ann-lift-bound} gives the higher Sobolev bound required by Corollary~\ref{hr-rem-periodic-gradients}. Applying that corollary and using \eqref{eq:ann-energy} gives
\begin{equation}
\label{hr-ann-lift-gradient-rate}
 \|Dv\|_{L^p(Q)}
 \le C\,\Delta^{\frac{\beta-1+2/p}{2\beta}},
 \qquad 2\le p\le\infty.
\end{equation}
For $G=(g-S_N)\circ E$, \eqref{eq:ann-coordinates} gives
\begin{equation}
\label{hr-ann-gradient-comparison}
 |DG|\le C(|Dv|+|v|).
\end{equation}
The radial zero traces and \eqref{hr-ann-lift-gradient-rate} at $p=\infty$
give $\|v\|_\infty\le L\|\partial_xv\|_\infty=o(1)$ as $\Delta\to0$.
Hence $|v|\le C|G|$ for small $\Delta$, and the same identity also implies
\[
 |Dv|\le C(|DG|+|G|).
\]
For $w=v$ or $G$, integration from the radial side $x=-L$ and the one-dimensional convolution inequality give, uniformly for $2\le p\le\infty$,
\[
 w(x,t)=\int_{-L}^{x}\partial_1w(s,t)\,ds,\qquad
 \|w\|_{L^p(Q)}\le L\|\partial_1 w\|_{L^p(Q)} .
\]
Combining this with the two derivative comparisons gives
\begin{equation}
\label{hr-ann-gradient-norm-equivalence}
 \|Dg-DS_N\|_{L^p(\mathbb A_q)}
 \asymp \|DG\|_{L^p(Q)}
 \asymp \|Dv\|_{L^p(Q)}.
\end{equation}
The first comparison uses $q\le e^x\le1$ and $d\mathcal L^2(E(x,t))=e^{2x}\,dx\,dt$. The weight contributes at most $q^{-2/p}\le q^{-1}$ for $p\ge2$, and $DE$ and its inverse are uniformly bounded. Thus the comparison constants are independent of $p$, as is the constant in \eqref{hr-ann-lift-gradient-rate}. This proves \eqref{hr-ann-gradient-rate}.

Assume now that $\varphi$ is $C^2$ near $s_N$.
Choose a fixed coordinate disk compactly contained in $Q$,
a point $z_*$ in this disk, and a nonzero function
$\psi\in C_c^\infty(B_1)$.
Consider the perturbations
\[
F_\varepsilon(z)
=Az+c\varepsilon^\beta\xi
\psi\left(\frac{z-z_*}{\varepsilon}\right),
\qquad |\xi|=1,
\]
and extend the perturbations periodically. Since $\beta>1$,
\[
\|DF_\varepsilon-A\|_{L^\infty(\mathbb R^2)}
\le Cc\varepsilon^{\beta-1}\longrightarrow 0.
\]
Hence, for sufficiently small $\varepsilon$,
the contraction mapping argument used in Lemma~\ref{lem:taylor}
shows that $F_\varepsilon$ is an orientation-preserving
bi-Lipschitz homeomorphism. 
For sufficiently small fixed $c>0$ and all sufficiently
small $\varepsilon>0$, these mappings satisfy
\eqref{hr-ann-lift-bound}.
They agree with $\ell_A$ near the radial boundary lines
and therefore descend to annular mappings $g_\varepsilon$
in the prescribed relative homotopy class. Their exponentiated maps satisfy
\[
 \Delta_N(g_\varepsilon)\asymp\varepsilon^{2\beta},
 \qquad
 \|Dg_\varepsilon-DS_N\|_{L^p(\mathbb A_q)}
 \asymp\varepsilon^{\beta-1+2/p},
\]
by the periodic energy comparison in the proof of
Corollary~\ref{hr-rem-periodic-gradients} and
\eqref{hr-ann-gradient-norm-equivalence}.  These relations prove the
stated optimality. The same family satisfies the asserted bound in
the original coordinates: for $0\le\ell\le m$, the chain rule gives
\[
 \|D^\ell(g_\varepsilon-S_N)\|_{L^r(\mathbb A_q)}
 \le Cc\,\varepsilon^{\beta-\ell+2/r}
 =Cc\,\varepsilon^{m-\ell}.
\]
Indeed, the support has area comparable to $\varepsilon^2$.
In the fixed coordinate charts, derivatives of order $\ell$ have
size at most $Cc\,\varepsilon^{\beta-\ell}$, and terms containing
further perturbation factors have additional positive powers of
$\varepsilon$. Taking the $L^r$ norm gives the displayed estimate.
\end{proof}

\section*{Acknowledgements}

This work was supported by the National Natural Science
Foundation of China (Grant No. 12471198).

\end{document}